\documentclass[11pt,a4paper]{article}
\usepackage[utf8]{inputenc}
\usepackage[T1]{fontenc}
\usepackage{amsmath,amssymb,amsthm,amsfonts,mathtools} \usepackage{geometry}  \usepackage{enumitem} \usepackage{cite} \usepackage[colorlinks=true,linkcolor=blue,citecolor=blue,urlcolor=blue]{hyperref}
\numberwithin{equation}{section}
\theoremstyle{plain}
\newtheorem{theorem}{Theorem}[section]

\newtheorem{lemma}[theorem]{Lemma}
\newtheorem{proposition}[theorem]{Proposition}

\theoremstyle{definition}
\newtheorem{definition}[theorem]{Definition}

\newtheorem{remark}[theorem]{Remark}

\def\XXint#1#2#3{{\setbox0=\hbox{$#1{#2#3}{\int}$}
		\vcenter{\hbox{$#2#3$}}\kern-.5\wd0}}

\DeclareMathSymbol{\subseteq}{\mathrel}{symbols}{"12}
\DeclareMathSymbol{\supseteq}{\mathrel}{symbols}{"13} 
\DeclareMathSymbol{\subsetneq}{\mathrel}{AMSb}{"28}                  \DeclareMathSymbol{\supsetneq}{\mathrel}{AMSb}{"29}    

\DeclareMathSymbol{\nsubseteq}{\mathrel}{AMSb}{"2A}                  

\DeclareMathSymbol{\nsupseteq}{\mathrel}{AMSb}{"2B}

\DeclareMathDelimiter{\langle}{\mathop}{symbols}{"68}{largesymbols}{"0A}
\DeclareMathDelimiter{\rangle}{\mathclose}{symbols}{"69}{largesymbols}{"0B}

\DeclareSymbolFont{txfontsA}{U}{txmia}{m}{it}
\SetSymbolFont{txfontsA}{bold}{U}{txmia}{bx}{it}
\DeclareFontSubstitution{U}{txmia}{m}{it}
\DeclareMathSymbol{\upalpha}{\mathord}{txfontsA}{"0B}
\DeclareMathSymbol{\upbeta}{\mathord}{txfontsA}{"0C}
\DeclareMathSymbol{\upgamma}{\mathord}{txfontsA}{"0D}
\DeclareMathSymbol{\updelta}{\mathord}{txfontsA}{"0E}
\DeclareMathSymbol{\upepsilon}{\mathord}{txfontsA}{"0F}
\DeclareMathSymbol{\upzeta}{\mathord}{txfontsA}{"10}
\DeclareMathSymbol{\upeta}{\mathord}{txfontsA}{"11}
\DeclareMathSymbol{\uptheta}{\mathord}{txfontsA}{"12}
\DeclareMathSymbol{\upiota}{\mathord}{txfontsA}{"13}
\DeclareMathSymbol{\upkappa}{\mathord}{txfontsA}{"14}
\DeclareMathSymbol{\uplambda}{\mathord}{txfontsA}{"15}
\DeclareMathSymbol{\upmu}{\mathord}{txfontsA}{"16}
\DeclareMathSymbol{\upnu}{\mathord}{txfontsA}{"17}
\DeclareMathSymbol{\upxi}{\mathord}{txfontsA}{"18}
\DeclareMathSymbol{\uppi}{\mathord}{txfontsA}{"19}
\DeclareMathSymbol{\uprho}{\mathord}{txfontsA}{"1A}
\DeclareMathSymbol{\upsigma}{\mathord}{txfontsA}{"1B}
\DeclareMathSymbol{\uptau}{\mathord}{txfontsA}{"1C}
\DeclareMathSymbol{\upupsilon}{\mathord}{txfontsA}{"1D}
\DeclareMathSymbol{\upphi}{\mathord}{txfontsA}{"1E}
\DeclareMathSymbol{\upchi}{\mathord}{txfontsA}{"1F}
\DeclareMathSymbol{\uppsi}{\mathord}{txfontsA}{"20}
\DeclareMathSymbol{\upomega}{\mathord}{txfontsA}{"21}
\DeclareMathSymbol{\upvarepsilon}{\mathord}{txfontsA}{"22}
\DeclareMathSymbol{\upvartheta}{\mathord}{txfontsA}{"23}
\DeclareMathSymbol{\upvarpi}{\mathord}{txfontsA}{"24}
\DeclareMathSymbol{\upvarrho}{\mathord}{txfontsA}{"25}
\DeclareMathSymbol{\upvarsigma}{\mathord}{txfontsA}{"26}
\DeclareMathSymbol{\upvarphi}{\mathord}{txfontsA}{"27}                   

\DeclareSymbolFont{ugmL}{OMX}{mdugm}{m}{n}
\SetSymbolFont{ugmL}{bold}{OMX}{mdugm}{b}{n}
\DeclareMathAccent{\wideparen}{\mathord}{ugmL}{"F3}

\def\pt{\partial}

\def\ra{\rightarrow}

\def\s{\subseteq}

\def\e{\epsilon}

\def\ol{\overline}

\def\vp{\varphi}
\def\lg{\langle}

\def\rg{\rangle}

\def\pt{\partial}

\def\om{\omega}
\def\Om{\Omega}
\def\la{\lambda}
\def\al{\alpha}
\def\be{\beta}
\def\de{\delta}
\def\ga{\gamma}

\def\Ga{\Gamma}

\def\ts{\times}
\def\ka{\kappa}

\def\iy{\infty}

\def\f{\frac}

\def\Span{{\rm{span}}}

\def\df{\mathrm d}

\def\wt{\widetilde}
\def\wh{\widehat}

\def\esssup{\operatorname*{ess\ \! sup}}

\def\hra{\hookrightarrow}

\def\mcL{\mathcal{L}}

\def\mcA{\mathcal{A}}

\def\mcN{\mathcal{N}}

	\DeclareMathOperator{\Div}{div}

	\DeclareMathOperator{\supp}{{supp}}

	\newcommand{\R}{\mathbb R}
	\newcommand{\N}{\mathbb N}

\begin{document}

\title{Boundary Stabilization of an Interior-Degenerate Wave Equation with Robin Damping via Approximation}

\author{ 	Dong-Hui Yang 
	\thanks{ School of Mathematics and Statistics, Central South University, Changsha 410075, P.R. China, donghyang@outlook.com}~~~
	Mengze Gu
	\thanks{The corresponding author: School of Mathematics and Science, Changsha Normal University, Changsha 410083, China, gu3059268737@gmail.com}~~~
	Wei Zhao	
	\thanks{School of Software Engineering, Changsha Institute of Technology, Changsha 410200, China, zhaowei1@ccsut.edu.cn}~~~
	Yuanzhi Zhou
	\thanks{ School of Mathematics and Statistics, Central South University, Changsha 410075, P.R. China, 262111122@csu.edu.cn}}
\date{}

\maketitle{}


\begin{abstract}
We study the boundary stabilization of a multi-dimensional wave equation featuring interior point degeneracy and Robin boundary damping. Because the diffusion coefficient vanishes at the origin, classical elliptic regularity does not directly justify the integrations by parts required by the multiplier argument. We address this difficulty by constructing a $C^{2,1}$ radial regularization and studying the resulting uniformly hyperbolic approximations. Using multiplier estimates, a weak observability inequality, and a compactness and uniqueness argument with an auxiliary elliptic problem, we establish an exponential energy decay estimate with constants independent of the regularization parameter. Passing to the limit yields exponential stability in $H_b^1(\Omega;|x|^\alpha)\times L^2(\Omega)$.
	
	\medskip
	
	\noindent\textbf{Keywords.} Degenerate wave equation, interior point degeneracy, boundary stabilization, Robin damping, regularization approximation, multiplier method. 
	
	\medskip
	
	\noindent\textbf{2020 Mathematics Subject Classification.} 35L05, 35L80, 93D15, 93D20, 35B40.

\end{abstract}

\section{Introduction}\label{S1}

Consider the following system:
\begin{equation}\label{06.23.1}
	\begin{cases}
		\partial_{tt}\vp - \Div(w \nabla \vp) = 0, & \text{in } \Om \ts (0,\iy), \\
		w\f{\pt \vp}{\pt \nu} + b\vp = -\be \pt_t\vp, & \text{on } \pt\Om \ts (0,\iy), \\ 
		\vp(0) = \vp^0,  \pt_t\vp(0) = \vp^1, & \text{in } \Om,
	\end{cases}
\end{equation}
where $\Om \s \R^N$ ($N \geq 2$) is a bounded smooth domain containing $0$, and $b > 0$ is a given constant. Here, the weight function is given by $w(x) = |x|^\al$ with $\al \in (0,2)$, and the boundary coefficient $\be$ satisfies
\begin{equation*}
	\be(x) = x \cdot \nu(x) \geq c_0 > 0, \text{ for all } x \in \pt\Om,
\end{equation*}
where $\nu(x)$ denotes the unit outward normal vector to $\pt\Om$. The initial data satisfy $\vp^0 \in H^1(\Om;w)$ and $\vp^1 \in L^2(\Om)$.

Assume that there exists $R_0 > 0$ such that $B(0,8R_0) \s \Om$, and set $M = \sup_{x\in\Om}|x|$. Finally, we denote the elliptic operator by
\begin{equation}\label{12.06.10}
	\mcA\vp = -\Div(w\nabla \vp).
\end{equation}

The boundary stabilization of uniformly hyperbolic equations has been extensively investigated over the past five decades. Foundational results on exact controllability and exponential energy decay via multiplier methods and observability inequalities were established in \cite{Chen,Chen1,Komornik,Lions,Russell}. In parallel, semigroup and spectral approaches, such as the Gearhart\textendash Pr\"uss theorem, the Arendt\textendash Batty\textendash Lyubich\textendash V\~u stability criterion, and resolvent estimates, provided powerful abstract tools for analyzing asymptotic, polynomial, and exponential stability of damped wave equations \cite{Arendt,Batty,Borichev,Gearhart,Lyubich,Pazy, Pruss,Triggiani,Weiss}. From a geometric perspective, microlocal analysis and Riemannian multiplier techniques yielded sharp geometric control conditions and variable-coefficient observability estimates \cite{Bardos,Coron,Laurent,Lebeau,LebeauRobbiano,Privat,Rousseau,Yao,Zuazua}. For uniformly elliptic equations with smooth coefficients and boundaries, standard regularity theory provides the regularity needed for multiplier identities when the initial and boundary data satisfy the appropriate compatibility conditions. Related non-homogeneous boundary value and Riccati frameworks are developed in \cite{Lasiecka,Lasiecka1}.

In physical and engineering applications (such as wave propagation in heterogeneous or singular media, acoustic scattering near point defects, and vibrating membranes with localized stiffness degradation), the diffusion coefficient may vanish at points or on subsets of the domain.

While Carleman estimates, null controllability, and shape design for degenerate parabolic equations have attracted substantial attention \cite{Fursikov,Guo,Wu,Wu1,Yang9,Yang,Yang8,Yang5}, the stabilization theory for degenerate hyperbolic equations remains largely open and far less developed. 
Existing results on degenerate wave stabilization have focused predominantly on one-dimensional models with boundary degeneracy \cite{Alabau,Fragnelli}. 

Yang et al. \cite{YangGuShokorZhouSDH} studied a two-dimensional wave equation on the unit square with the isotropic diffusion matrix $x_2^\alpha I_2$, $0<\alpha<1$, subject to homogeneous Dirichlet conditions on the bottom and vertical sides and velocity feedback on the top side. Combining a modal decomposition with resolvent estimates and semigroup decay theory, they established strong stability in the energy space and the optimal logarithmic energy decay rate $[\log(2+t)]^{-(2-\alpha)}$ for initial data in the domain of the generator. The optimality was proved by constructing exponentially accurate quasimodes localized near the degenerate bottom boundary. These results illustrate how localization near a degenerate boundary can obstruct uniform exponential stabilization. For multi-dimensional wave equations with an interior degeneracy point ($N \geq 2$), the lack of uniform ellipticity invalidates classical $H^{2}$-regularity near the singular point $x=0$, making formal integrations by parts with radial multipliers $x\cdot\nabla\vp$ delicate to justify directly. 

The present work addresses this gap and exhibits three distinctive features:

(1) \emph{Interior point degeneracy in higher dimensions:} Unlike boundary-degenerate 1-D models, the weight $w(x)=\vert{}x\vert{}^\al$ vanishes strictly inside $\Om$ in dimension \(N \geq 2\), requiring weighted Sobolev spaces $H^1(\Om;w)$ and Hardy-type inequalities \cite{Brezis,GC,Heinonen,Wu,Wu1}, while controllability and non-homogeneous boundary frameworks in related degenerate settings were recently initiated in \cite{Yang3,Yang2}.

(2) \emph{Robin boundary dissipation:} The boundary condition $w\f{\pt\vp}{\pt\nu}+b\vp = -\be\pt_t\vp$ ($b>0$) couples elastic restoring forces with velocity damping, requiring a careful auxiliary elliptic reduction to eliminate lower-order boundary displacement traces without invoking classical unique continuation across the interior degeneracy.

(3) \emph{Regularization approximation scheme:} To overcome the lack of regularity near $x=0$, we construct a $C^{2,1}$ radial regularization $w_\e(x)=\psi_\e^\al(\vert{}x\vert{})$ that yields uniformly hyperbolic approximating systems. We prove exponential decay constants independent of $\e$ and pass to the limit $\e \ra 0^+$ via compactness and energy lower semicontinuity. 

Our main stabilization results are stated in Theorems \ref{06.26.T2} and \ref{06.29.T1}. The approximation result used in passing to the degenerate limit is given in Theorem \ref{06.26.T1}.

The remainder of this paper is organized as follows. In Section~\ref{S2}, we introduce the weighted Sobolev spaces, establish a weighted Poincar\'e-Friedrichs inequality, analyze the spectrum of $\mcA$, and state the well-posedness of weak solutions. Section~\ref{S3} develops the $C^{2,1}$ regularization scheme and proves the convergence of approximating solutions as $\e\ra 0^+$. Section~\ref{S4} establishes the uniform exponential decay for the approximating systems and deduces Theorem~\ref{06.29.T1}. Finally, Section~\ref{SA} provides the proofs of the well-posedness results.

\section{Preliminaries}\label{S2}
This section collects the functional-analytic framework needed throughout the paper. Specifically, we define the weighted Sobolev spaces, prove a weighted Poincar\'e-Friedrichs inequality, examine the spectral properties of the elliptic operator $\mcA$, and formulate the well-posedness theory for weak solutions.

\subsection{Weighted Sobolev spaces}\label{S2.1}
All function spaces in this paper are over $\mathbb R$. Define
\begin{equation*}
	\wh H^1(\Om;w)=\left\{u\in L^2(\Om)\colon \int_\Om w|\nabla u|^2\df x<+\iy\right\}. 
\end{equation*}
The inner product and norm on $\wh H^1(\Om;w)$ are defined by 
\begin{equation*}
	(u,v)_{\wh H^1(\Om;w)}=\int_\Om (uv+w\nabla u\cdot \nabla v)\df x,\quad \|u\|_{\wh H^1(\Om;w)}=(u,u)_{\wh H^1(\Om;w)}^{\f{1}{2}}, 
\end{equation*}
respectively. 
Set 
\begin{equation*}
	\begin{split} 
		H_0^1(\Om;w) &= \text{the closure of } C_0^\iy(\Om) \text{ in } \wh H^1(\Om;w), \\
		H^1(\Om;w) &= \text{the closure of } C^\iy(\ol\Om) \text{ in } \wh H^1(\Om;w). 
	\end{split} 
\end{equation*}

Note that $w$ is bounded above and below by positive constants on $\Om - B(0,R_0)$, so $H^1(\Om - B(0,R_0);w) = H^1(\Om - B(0,R_0))$ with equivalent norms. Hence, the trace on $\pt\Om$ coincides with the classical Sobolev trace, and the trace theorem yields
\begin{equation*}
	\|u\|_{L^2(\pt\Om)} \leq C \|u\|_{H^1(\Om- B(0,R_0))} \leq C \|u\|_{H^1(\Om;w)}, \text{ for all } u \in H^1(\Om;w).
\end{equation*}
Consequently, we can equip $H^1(\Om;w)$ with an equivalent inner product and norm defined by
\begin{equation*}
	(u,v)_{H_b^1(\Om;w)} = \int_\Om (uv + w\nabla u\cdot \nabla v)\df x + b\int_{\pt\Om} uv\df S, \quad \|u\|_{H_b^1(\Om;w)} = (u,u)_{H_b^1(\Om;w)}^{\f{1}{2}},
\end{equation*}
respectively. We denote the space $H^1(\Om;w)$ endowed with this inner product by $H_b^1(\Om;w)$, and its dual space with pivot space $L^2(\Om)$ by $H_b^{-1}(\Om;w)$.

From \cite{GC,Heinonen}, it follows that $\wh H^1(\Om;w)$, $H_0^1(\Om;w)$, and $H^1(\Om;w)$ (and hence $H_b^1(\Om;w)$) are Hilbert spaces.

\begin{lemma}[{\cite[Lemma 3.1 and Theorem 3.4]{Wu}, or \cite[Lemmas 2.1 and 2.2]{Wu1} }]\label{06.23.L1}
	Let $N\geq 2$ and $\al\in (0,2)$. Then 
	
	(i) for all $u\in H_0^1(\Om;w)$, 
	\begin{equation*}
		\int_\Om |x|^{\al-2}u^2\df x\leq \f{4}{(N-2+\al)^2}\int_\Om  |x|^\al \nabla u\cdot \nabla u\df x,  
	\end{equation*}
	
	(ii) the embedding $H_0^1(\Om;w)\hra L^2(\Om)$ is compact. 
\end{lemma}

\begin{lemma}\label{06.23.L2}
	The embedding $H^1(\Om;w)\hra L^2(\Om)$ is compact. 
\end{lemma}

\begin{proof}
	Let $\{u_n\}_{n\in\N}\s H^1(\Om;w)$ be a bounded sequence. 
	Choose a cutoff function $\zeta\in C^\iy(\ol\Om)$ satisfying $0\leq \zeta \leq 1$, 
	\begin{equation*}
		\zeta=1 \text{ on } B(0,3R_0), \quad \zeta=0 \text{ on } \Om- B(0,4R_0),  \text{ and }  |\nabla \zeta|\leq C, 
	\end{equation*}
	where $C>0$ is a constant depending only on $R_0$. For each $n\in\N$, we decompose $u_n=u_n^{(1)}+u_n^{(2)}$ with $u_n^{(1)}=\zeta u_n$ and $u_n^{(2)}=(1-\zeta) u_n$. 
	
	Since $\supp \zeta \s B(0,5R_0) \s \Om$, it follows that $u_n^{(1)}\in H_0^1(\Om;w)$ and $u_n^{(2)}\in H^1(\Om- B(0,2R_0))$. Moreover, using $|a+b|^2 \leq 2(|a|^2+|b|^2)$, we have
	\begin{equation*}
		\begin{split}
			\|u_n^{(1)}\|_{H_0^1(\Om;w)}^2
			&=\int_\Om \left(|u_n^{(1)}|^2+w|\nabla u_n^{(1)}|^2\right)\df x\\
			&\leq 2\int_\Om \left( \zeta^2|u_n|^2+w|\nabla\zeta|^2|u_n|^2+\zeta^2w|\nabla u_n|^2\right)\df x \leq C\int_\Om \left(|u_n|^2+w|\nabla u_n|^2\right)\df x,
		\end{split}
	\end{equation*}
	and 
	\begin{equation*}
		\begin{split} 
			\|u_n^{(2)}\|_{H^1(\Om- B(0,2R_0))}^2
			&=\int_{\Om- B(0,2R_0)} \left(|u_n^{(2)}|^2+|\nabla u_n^{(2)}|^2\right)\df x\\
			&\leq 2\int_{\Om- B(0,2R_0)}\left((1-\zeta)^2|u_n|^2+|\nabla\zeta|^2 |u_n|^2+(1-\zeta)^2|\nabla u_n|^2\right)\df x\\
			&\leq 2\int_{\Om}\left((1-\zeta)^2|u_n|^2+|\nabla\zeta|^2 |u_n|^2+\f{1}{(2R_0)^\al}(1-\zeta)^2w|\nabla u_n|^2\right)\df x\\
			&\leq C\int_\Om \left(|u_n|^2+w|\nabla u_n|^2\right)\df x,  
		\end{split}
	\end{equation*}
	where the positive constants $C$ depend only on $\al, R_0$, and $M$. 
	
	Note that the embeddings $H_0^1(\Om;w)\hra L^2(\Om)$ and $H^1(\Om- B(0,2R_0))\hra L^2(\Om- B(0,2R_0))$ are compact by Lemma \ref{06.23.L1} (ii) and the Rellich-Kondrachov compactness theorem, respectively. Hence, passing to a subsequence (still denoted by $\{u_n\}$), there exist $u^{(1)}\in H_0^1(\Om;w)$ and $u^{(2)}\in H^1(\Om- B(0,2R_0))$ such that
	\begin{equation*}
		u_n^{(1)}\ra u^{(1)} \text{ weakly in } H_0^1(\Om;w), \quad 
		u_n^{(2)}\ra u^{(2)} \text{ weakly in } H^1(\Om- B(0,2R_0)),
	\end{equation*}
	and
	\begin{equation*}
		u_n^{(1)}\ra u^{(1)} \text{ strongly in }L^2(\Om), \qquad u_n^{(2)}\ra u^{(2)} \text{ strongly in } L^2(\Om- B(0,2R_0)). 
	\end{equation*}
	Since $u_n^{(2)} = 0$ on $B(0,3R_0) - B(0,2R_0)$, extending $u^{(2)}$ by zero inside $B(0,2R_0)$ (still denoted by $u^{(2)}$), we obtain $u^{(2)} \in H^1(\Om;w)$ and $u_n^{(2)} \ra u^{(2)}$ strongly in $L^2(\Om)$. Consequently,
	\begin{equation*}
		u_n = u_n^{(1)} + u_n^{(2)} \ra u^{(1)} + u^{(2)}  \text{ strongly in } L^2(\Om),
	\end{equation*}
	with $u^{(1)} + u^{(2)} \in H^1(\Om;w)$. This completes the proof. 
\end{proof}

\begin{lemma}\label{06.23.L3}
	There exists a positive constant $C$, depending only on $\al, \Om$, and $b$, such that for all $u\in H_b^1(\Om;w)$, 
	\begin{equation*}
		\int_\Om u^2\df x\leq C\left(\int_\Om w|\nabla u|^2\df x+b\int_{\pt \Om} u^2\df S\right). 
	\end{equation*}
\end{lemma}

\begin{proof}
	We argue by contradiction. Suppose that for each $n\in\N$, there exists $u_n\in H_b^1(\Om;w)$ such that 
	\begin{equation*}
		\int_\Om |u_n|^2\df x > n^2\left(\int_\Om w|\nabla u_n|^2\df x+b\int_{\pt\Om} |u_n|^2\df S\right). 
	\end{equation*}
	Clearly, $\|u_n\|_{L^2(\Om)}>0$. Setting $\wh u_n = \f{u_n}{\|u_n\|_{L^2(\Om)}}$, we have $\|\wh u_n\|_{L^2(\Om)}=1$ and
	\begin{equation*}
		\int_\Om w |\nabla \wh u_n|^2\df x + b\int_{\pt\Om} |\wh u_n|^2\df S < \f{1}{n^2},
	\end{equation*}
	which implies that $\{\wh u_n\}_{n\in\N}$ is bounded in $H^1(\Om;w)$. By Lemma \ref{06.23.L2} and the trace inequality, passing to a subsequence (still denoted by $\{\wh u_n\}$), there exists $\wh u\in H^1(\Om;w)$ such that 
	\begin{equation*}
		\wh u_n\ra \wh u\text{ weakly in } H^1(\Om;w), \  \wh u_n\ra \wh u\text{ weakly in } L^2(\pt\Om),  \text{ and }  \wh u_n \ra \wh u \text{ strongly in } L^2(\Om). 
	\end{equation*}
	By the weak lower semicontinuity of the norm, we obtain
	\begin{equation*}
		\int_\Om w|\nabla \wh u|^2\df x + b\int_{\pt\Om} |\wh u|^2\df S \leq \liminf_{n\ra\iy}\left(\int_\Om w |\nabla \wh u_n|^2\df x + b\int_{\pt\Om} |\wh u_n|^2\df S\right) = 0.
	\end{equation*}
Since $w>0$ a.e.~in $\Om$, it follows that $\nabla \wh u=0$ a.e.~in $\Om$, and thus $\wh u=C$ a.e.~in $\Om$ for some constant $C\in\R$ (as $\Om$ is connected). Moreover, since $b>0$ and $|\pt\Om|>0$, the equality $bC^2|\pt\Om| = b\int_{\pt\Om}|\wh u|^2\df S = 0$ yields $C=0$. This contradicts $\|\wh u\|_{L^2(\Om)} = \lim_{n\ra\iy}\|\wh u_n\|_{L^2(\Om)} = 1$. This completes the proof. 
\end{proof}

\begin{remark}\label{06.30.R1}
	By Lemma \ref{06.23.L3}, the functional
	\begin{equation*}
		\|u\|_{H_b^1(\Om;w)} = \left(\int_\Om w|\nabla u|^2\df x + b\int_{\pt\Om} u^2\df S\right)^{\f{1}{2}}
	\end{equation*}
	defines an equivalent norm on $H_b^1(\Om;w)$, induced by the inner product
	\begin{equation*}
		(u,v)_{H_b^1(\Om;w)} = \int_\Om w\nabla u\cdot \nabla v\df x + b\int_{\pt\Om} uv\df S.
	\end{equation*}
Throughout this paper, we endow $H_b^1(\Om;w)$ with this equivalent inner product and norm.
\end{remark}

\subsection{Spectrum}\label{S2.2}
We define the operator
\[
\mcA:H_b^1(\Om;w)\longrightarrow H_b^{-1}(\Om;w)
\]
and the bilinear form
\[
a:H_b^1(\Om;w)\times H_b^1(\Om;w)\longrightarrow\R
\]
by
\begin{equation}\label{12.06.9}
	\begin{split} 
	&\lg \mcA u, v\rg_{H_b^{-1}(\Om;w), H_b^1(\Om;w)} \\
	&= a(u,v) := \int_\Om w\nabla u\cdot \nabla v\df x + b\int_{\pt\Om} uv\df S, \text{ for all } u, v\in H_b^1(\Om;w).
	\end{split} 
\end{equation}
By the Cauchy-Schwarz inequality, we have
\begin{equation*}
	\begin{split}
		&\left|\lg \mcA u, v\rg_{H_b^{-1}(\Om;w), H_b^1(\Om;w)}\right|\\
		&\leq \left(\int_\Om w|\nabla u|^2\df x\right)^{\f{1}{2}}\left(\int_\Om w|\nabla v|^2\df x\right)^{\f{1}{2}} + \left(b\int_{\pt\Om} u^2\df S\right)^{\f{1}{2}}\left(b\int_{\pt \Om}v^2\df S\right)^{\f{1}{2}}\\
		&\leq \|u\|_{H_b^1(\Om;w)}\|v\|_{H_b^1(\Om;w)}, \text{ for all } u, v\in H_b^1(\Om;w), 
	\end{split} 
\end{equation*}
which implies that $\mcA$ is a bounded linear operator (with $\|\mcA\|_{\mcL(H_b^1(\Om;w), H_b^{-1}(\Om;w))} \leq 1$).

Next, we consider the realization of the form operator $\mcA$ in $L^2(\Om)$, still denoted by $\mcA$. Its domain is defined by
\[
\begin{split}
	D(\mcA)=\{u\in H_b^1(\Om;w):\ &\text{there exists }
	F\in L^2(\Om)\text{ such that}\\
	&a(u,v)=(F,v)_{L^2(\Om)}
	\text{ for every }v\in H_b^1(\Om;w)\}.
\end{split}
\]
For such a function $u$, we set $\mcA u=F$. Membership of $\mcA u$ in $L^2(\Om)$ is understood through the pivot embedding $L^2(\Om)\hookrightarrow H_b^{-1}(\Om;w)$, and includes the homogeneous Robin condition in the weak sense. It is stronger than the condition $-\Div(w\nabla u)\in L^2(\Om)$ in the spatial interior alone. By Lemma~\ref{06.23.L3}, the Lax--Milgram theorem, and the symmetry of $a$, this realization is positive, bijective, and self-adjoint. Since $H_b^1(\Om;w)\hookrightarrow L^2(\Om)$ is compact, its inverse is compact, self-adjoint, and positive.

Consequently, by the spectral theorem for compact symmetric operators (see \cite[Theorem 7 in Appendix D.6, p.~728]{Evans}), the operator $\mcA$ admits a sequence of positive eigenvalues
\begin{equation*}
	0<\la_1\leq \la_2\leq \la_3\leq \cdots \ra +\iy,
\end{equation*}
and the corresponding eigenfunctions $\{\Phi_n\}_{n\in\N} \s D(\mcA)$ form an orthonormal basis of $L^2(\Om)$. More precisely, each pair $(\la_n, \Phi_n)$ satisfies the eigenvalue problem
\begin{equation}\label{06.23.3}
	\begin{cases}
		-\Div(w\nabla \Phi_n)=\la_n\Phi_n, &\text{in }\Om, \\
		w\f{\pt \Phi_n}{\pt \nu}+b\Phi_n=0, &\text{on } \pt\Om, 
	\end{cases}
\end{equation}
in the weak sense, which is equivalent to
\begin{equation}\label{06.23.4}
	(\Phi_n, v)_{H_b^1(\Om;w)}=\la_n (\Phi_n, v)_{L^2(\Om)}, \text{ for all } v\in H_b^1(\Om;w). 
\end{equation}

For any $\theta\geq 0$, we define the fractional power space
\begin{equation}\label{12.06.1}
	D(\mcA^\theta)=\left\{u\in L^2(\Om)\colon \sum_{n=1}^\iy \la_n^{2\theta}(u,\Phi_n)_{L^2(\Om)}^2<+\iy\right\},
\end{equation}
endowed with the inner product and norm
\begin{equation}\label{12.06.2}
	(u,v)_{D(\mcA^\theta)}=\sum_{n=1}^\iy \la_n^{2\theta}(u,\Phi_n)_{L^2(\Om)}(v,\Phi_n)_{L^2(\Om)},\quad \|u\|_{D(\mcA^\theta)}=(u,u)_{D(\mcA^\theta)}^{\f{1}{2}},
\end{equation}
respectively. Clearly, $D(\mcA^\theta)$ is a Hilbert space. Moreover, we have $D(\mcA^0)=L^2(\Om)$, $D(\mcA^{\f{1}{2}})=H_b^1(\Om;w)$ (with equal norms), and $D(\mcA^1)=D(\mcA)$.

\subsection{Weak solutions}\label{S2.3}

We denote by $\ga \colon H_b^1(\Om;w)\ra L^2(\pt\Om)$ the trace operator, and define the bounded symmetric bilinear form $B \colon H_b^1(\Om;w) \times H_b^1(\Om;w) \ra \R$ by
\begin{equation}\label{12.06.3}
	B(u,v) = \int_{\pt\Om} \be(\ga u)(\ga v)\df S,  \text{ for all } u,v\in H_b^1(\Om;w).
\end{equation}
From Remark \ref{06.30.R1}, it immediately follows that for all $u\in H_b^1(\Om;w)$,
\begin{equation}\label{12.06.7}
	a(u,u) = \|u\|_{H_b^1(\Om;w)}^2, \quad B(u,u) = \|\sqrt{\be}\,\ga u\|_{L^2(\pt\Om)}^2 \leq b^{-1}\|\be\|_{L^\iy(\pt\Om)}\|u\|_{H_b^1(\Om;w)}^2,
\end{equation}
and
\begin{equation}\label{12.06.8}
	\|\ga u\|_{L^2(\pt\Om)} \leq b^{-\f{1}{2}}\|u\|_{H_b^1(\Om;w)}.
\end{equation}

Let $Q=\Om\ts (0,T)$ with $T>0$, and $\Sigma=\pt\Om\ts (0,T)$. Consider the following initial-boundary value problem:
\begin{equation}\label{06.23.5}
	\begin{cases}
		\pt_{tt}\vp-\Div(w\nabla\vp)=f, &\text{in }Q,\\
		w\f{\pt\vp}{\pt\nu}+b\vp=-\be \pt_t\vp, &\text{on }\Sigma, \\
		\vp(0)=\vp^0, \pt_t\vp(0)=\vp^1, &\text{in }\Om, 
	\end{cases}
\end{equation}
where $f\in L^2(Q)$, $\vp^0\in H_b^1(\Om;w)$, and $\vp^1\in L^2(\Om)$. 

\begin{definition}\label{06.24.D1}
	Let $N\geq 2$, $\al\in (0,2)$, $\vp^0\in H_b^1(\Om;w)$, $\vp^1\in L^2(\Om)$, and $f\in L^2(Q)$. We say that a function
	\begin{equation*}
		\vp\in L^2(0,T; H_b^1(\Om;w)), 
	\end{equation*}
	with
	\begin{equation*}
		\pt_t\vp \in L^2(Q), \quad \pt_{tt}\vp\in L^2(0,T; H_b^{-1}(\Om;w)), \quad \ga\vp\in H^1(0,T; L^2(\pt\Om))
	\end{equation*}
	is a weak solution to \eqref{06.23.5} with respect to $(\vp^0,\vp^1,f)$ if:
	
	(i) for a.e.~$t\in [0,T]$ and all $v\in H_b^1(\Om;w)$, 
		\begin{equation*}
			\lg \pt_{tt}\vp(t), v\rg_{H_b^{-1}(\Om;w),H_b^1(\Om;w)} + a(\vp(t),v) + \int_{\pt\Om} \be \, \pt_t(\ga\vp)(t)(\ga v)\df S = \int_\Om f(t)v\df x,
		\end{equation*}
		
		(ii) $\vp(0)=\vp^0$ in $L^2(\Om)$ and $\pt_t\vp(0)=\vp^1$ in $H_b^{-1}(\Om;w)$. 
\end{definition}

\begin{theorem}\label{06.24.T1}
	Let $N\geq 2$, $\al\in (0,2)$, $\vp^0\in H_b^1(\Om;w)$, $\vp^1\in L^2(\Om)$, and $f\in L^2(Q)$. Then there exists a unique weak solution 
	\begin{equation*}
		\vp\in L^\iy(0,T; H_b^1(\Om;w)) 
	\end{equation*}
	with 
	\begin{equation*}
		\pt_t\vp \in L^\iy(0,T;L^2(\Om)), \quad \pt_{tt}\vp\in L^2(0,T; H_b^{-1}(\Om;w)),  \text{ and }  \ga\vp\in H^1(0,T; L^2(\pt\Om))
	\end{equation*}
	to \eqref{06.23.5} with respect to $(\vp^0,\vp^1,f)$. Moreover, the following energy estimate holds:
	\begin{equation}\label{06.24.2}
		\begin{split}
			&\esssup_{t\in [0,T]}\left(\|\pt_t\vp(t)\|_{L^2(\Om)}^2+\|\vp(t)\|_{H_b^1(\Om;w)}^2\right) +\|\sqrt{\be}\,\pt_t(\ga\vp)\|_{L^2(\Sigma)}^2\\
			&\leq C\left(\|\vp^0\|_{H_b^1(\Om;w)}^2+\|\vp^1\|_{L^2(\Om)}^2+\|f\|_{L^2(Q)}^2\right), 
		\end{split}
	\end{equation}
	where the positive constant $C$ depends only on $\al, b, \Om$, and $T$. 
	
	Furthermore, if we define the energy functional by
	\begin{equation}\label{12.06.4}
		E(t) = \f{1}{2}\left(\|\pt_t\vp(t)\|_{L^2(\Om)}^2 + a(\vp(t),\vp(t))\right), \text{ for } t\in [0,T],
	\end{equation}
	then the following energy identity holds for all $0\leq s\leq t\leq T$:
	\begin{equation}\label{12.06.5}
		E(t) + \int_s^t\int_{\pt\Om}\be |\pt_\tau(\ga\vp)(\tau)|^2\df S\df \tau = E(s) + \int_s^t (f(\tau),\pt_\tau\vp(\tau))_{L^2(\Om)}\df \tau. 
	\end{equation}
\end{theorem}

We postpone the proof of this theorem to Section \ref{SA}.

\begin{remark}\label{12.06.R2}
The boundary condition in \eqref{06.23.5} can also be interpreted as a space-time conormal identity. Specifically, for any $h\in C_0^\iy(\Sigma)$, choose a smooth lifting $\psi \in C^\iy(\ol{Q})$ supported in $(\ol{\Om} - B(0,R_0)) \ts (0,T)$ such that $\ga\psi=h$, and define the conormal derivative $\mcN\vp \in \mathcal{D}'(\Sigma)$ by
	\begin{equation*}
		\lg \mcN \vp, h\rg_{\mathcal{D}'(\Sigma), \mathcal{D}(\Sigma)} = \iint_Q \left(\vp\pt_{tt}\psi + w\nabla\vp \cdot \nabla\psi - f\psi\right)\df x\df t. 
	\end{equation*}
Let $\psi_1$ and $\psi_2$ be two admissible liftings of $h$, and set $\theta=\psi_1-\psi_2$. Then $\ga\theta=0$, and $\theta$ is supported away from the time endpoints. Applying Definition~\ref{06.24.D1} (i) to $\theta(t)$, integrating in time, and integrating twice by parts in the time derivative gives
\[
\iint_Q\bigl(\vp\pt_{tt}\theta
+w\nabla\vp\cdot\nabla\theta-f\theta\bigr)
\df x\df t=0.
\]
Thus the conormal derivative is independent of the lifting. The difference of the liftings need only have zero boundary trace. It need not have compact support in the spatial interior. Furthermore, testing Definition \ref{06.24.D1} (i) against $\psi(t)$ and integrating by parts in time yields
\begin{equation*}
\mcN\vp = -b\ga\vp - \be\,\pt_t(\ga\vp) \in L^2(\Sigma). 
\end{equation*}
In particular, for smooth solutions, $\mcN\vp = w\f{\pt\vp}{\pt\nu}$ on $\Sigma$. 
\end{remark}

\begin{proposition}\label{06.25.P1}
Let $N\geq 2$, $\al\in (0,2)$, $\vp^0\in H_b^1(\Om;w)$, $\vp^1\in L^2(\Om)$, and $f\in L^2(Q)$. Then a function
	\begin{equation*}
		\vp\in L^2(0,T; H_b^1(\Om;w)) 
	\end{equation*} 
	with 
	\begin{equation*}
		\pt_t\vp \in L^2(Q), \quad \pt_{tt}\vp\in L^2(0,T; H_b^{-1}(\Om;w)), \mbox{ and } \ga\vp \in H^1(0,T; L^2(\pt\Om)) 
	\end{equation*}
	is a weak solution to \eqref{06.23.5} corresponding to the data $(\vp^0,\vp^1,f)$ if and only if it satisfies
	\begin{equation}\label{06.23.6}	
		\begin{split}
			&\iint_Q \vp\pt_{tt}\psi\df x\df t+\int_0^T a(\vp(t), \psi(t))\df t+\iint_{\Sigma} \be\,\pt_t(\ga\vp)(\ga\psi)\df S\df t\\
			&=\iint_Qf\psi\df x\df t+\int_\Om \vp^1\psi(0)\df x-\int_\Om \vp^0\pt_t\psi(0)\df x,
		\end{split}
	\end{equation}
	for all $\psi\in C^\iy(\ol Q)$ with $\psi(T)=\pt_t\psi(T)=0$. 
\end{proposition}

We postpone the proof of this proposition to Section \ref{SA}.

\section{Approximation scheme}\label{S3}
To overcome the interior degeneracy at the origin, we develop a $C^{2,1}$ regularization scheme and prove the convergence of the approximating solutions as $\e\ra 0^+$. Throughout this section (unless stated otherwise), we assume $\e\in (0,R_0)$ and denote $B_\e=B(0,\e)$.

Throughout the remainder of the paper, we set $w_0=w$. For $\e=0$, the notation for the approximating problem is understood as the corresponding notation for the original degenerate problem.

For the compactness argument in Section~\ref{S4}, we also define the endpoint weight
\[
w_{R_0}(x)=\psi_{R_0}^{\al}(|x|)
\]
using the same formula \eqref{12.20.1}. The constructions and results of Subsections~\ref{S3.1}--\ref{S3.3} remain valid at $\e=R_0$: indeed,
\[
w\leq w_{R_0}\leq M^{\al},\qquad
w_{R_0}\geq(3R_0/8)^{\al}>0,
\qquad w_{R_0}=w\quad\hbox{on }\Om-B_{R_0}.
\]
All energy estimates used there have the same constants. In the proof of Theorem~\ref{06.26.T2}, auxiliary forms, energies, and solution problems are henceforth also understood at $\e=R_0$. The multiplier argument of Step 1 applies at this endpoint without alteration. In particular, \eqref{12.07.13} holds for $0<\e\leq R_0$ with the same $C_0$ and $\om_0$.
\subsection{Weighted Sobolev spaces}\label{S3.1}

\begin{lemma}\label{12.17.L1}
For every $\e\in(0,R_0)$, there exists a function $\psi_\e\in C^{2,1}(\R)$ such that
	\begin{equation*}
		\psi_\e(x) = |x| \text{  for } |x| \geq \e,\   |x| \leq \psi_\e(x) \leq \e \text{  on } [-\e, \e],
	\end{equation*}
	and
\begin{equation}\label{12.16.1}
\begin{gathered}
	\psi_\e\geq\frac{3\e}{8}\quad\text{on }\R,\\
	\|\psi_\e'\|_{L^\infty(\R)}\leq C,\qquad
	\|\psi_\e''\|_{L^\infty(\R)}\leq\frac C\e,\qquad
	\|\psi_\e'''\|_{L^\infty(\R)}\leq\frac C{\e^2}.
\end{gathered}
\end{equation}
Here $\psi_\e'''$ is the weak third derivative, and $C>0$ is an absolute constant independent of $\e$.
\end{lemma}

\begin{proof}
On $[-\e,\e]$, we seek a polynomial $\psi_\e(x)=\sum_{i=0}^4 a_i x^{4-i}$ satisfying
	\[
	\psi_\e(\pm\e)=\e,\qquad
	\psi_\e'(\pm\e)=\pm1,\qquad
	\psi_\e''(\pm\e)=0.
	\]
	Solving these conditions and extending by $|x|$ gives
	\begin{equation}\label{12.20.1}
		\psi_\e(x)=
		\begin{cases}
			\displaystyle
			\frac{3\e}{8}+\frac{3x^2}{4\e}-\frac{x^4}{8\e^3},
			& |x|\leq\e,\\[4pt]
			|x|, & |x|\geq\e.
		\end{cases}
	\end{equation}
The matching conditions imply $\psi_\e\in C^{2,1}(\mathbb R)$. Direct calculation verifies all the stated bounds, with the third derivative understood almost everywhere.
\end{proof}

\begin{remark} \label{06.28.R1}
Set $r=|x|$. A direct calculation gives
\[
\psi_\e(r)-r\psi_\e'(r)
=\frac{3}{8\e^3}(\e^2-r^2)^2\geq0
\quad\text{for }0\leq r\leq\e,
\]
whereas $\psi_\e(r)-r\psi_\e'(r)=0$ for $r\geq\e$.
\end{remark}

Define
\begin{equation}\label{06.25.12}
	w_\e(x)=\psi_\e^\al(|x|), \mbox{ for } x\in \Om. 
\end{equation}
As in Section~\ref{S2}, we define
\[
H_0^1(\Om;w_\e),\qquad H^1(\Om;w_\e),
\qquad H_b^1(\Om;w_\e).
\]
For example, $H_b^1(\Om;w_\e)$ is $H^1(\Om)$ equipped with the norm
\[
\|u\|_{H_b^1(\Om;w_\e)}^2
=\int_\Om w_\e|\nabla u|^2\df x
+b\int_{\pt\Om}|\ga u|^2\df S.
\]
For each fixed $\e>0$, the weight $w_\e$ is bounded above and below by positive constants. Hence $H_0^1(\Om;w_\e)=H_0^1(\Om)$ and $H^1(\Om;w_\e)=H^1(\Om)$ as sets, with equivalent norms.
\begin{lemma}\label{06.25.L1}
Let $\e\in (0,R_0)$. There exists a positive constant $C$, depending only on $N, \al, \Om$, and $b$ (and independent of $\e$), such that for all $u\in H_b^1(\Om;w_\e)$, 
	\begin{equation*}
		\int_\Om u^2\df x\leq C\left(\int_\Om w_\e|\nabla u|^2\df x+b\int_{\pt \Om}u^2\df S\right). 
	\end{equation*}
\end{lemma}

\begin{proof}
Let $u\in H_b^1(\Om;w_\e) = H^1(\Om)$. Since $C^\iy(\ol\Om)$ is dense in $H^1(\Om)$ and $w_\e \geq w$ on $\Om$, we have $H_b^1(\Om;w_\e) \s H_b^1(\Om;w)$. In particular, $u\in H_b^1(\Om;w)$. Applying Lemma \ref{06.23.L3} and using $w \leq w_\e$ on $\Om$ again, we obtain a positive constant $C$, depending only on $N, \al, \Om$, and $b$ (independent of $\e$), such that 
	\begin{equation*}
		\int_\Om u^2\df x\leq C\left(\int_\Om w|\nabla u|^2\df x+b\int_{\pt\Om} u^2\df S\right)\leq C\left(\int_\Om w_\e |\nabla u|^2\df x+b\int_{\pt\Om} u^2\df S\right). 
	\end{equation*}
	This proves the lemma. 
\end{proof}

\begin{remark}\label{06.25.R1}
The proof shows that the constant in Lemma \ref{06.25.L1} can be chosen to be the same as that in Lemma \ref{06.23.L3}. In particular, it is independent of $\e$.

Throughout this paper, we equip $H_b^1(\Om;w_\e)$ with the following inner product and induced norm:
\begin{equation*}
	(u,v)_{H_b^1(\Om;w_\e)} = \int_\Om w_\e\nabla u\cdot \nabla v\df x + b\int_{\pt \Om} uv\df S, \quad \|u\|_{H_b^1(\Om;w_\e)} = (u,u)_{H_b^1(\Om;w_\e)}^{\f{1}{2}}.
\end{equation*}
\end{remark}

\subsection{Spectrum}\label{S3.2}

We define the operator
\[
\mcA_\e:H_b^1(\Om;w_\e)\longrightarrow H_b^{-1}(\Om;w_\e)
\]
and the bilinear form
\[
a_\e:H_b^1(\Om;w_\e)\times H_b^1(\Om;w_\e)\longrightarrow\R
\]
by
\begin{equation}\label{06.26.2}
	\lg \mcA_\e u, v\rg_{H_b^{-1}(\Om;w_\e),H_b^1(\Om;w_\e)} = a_\e(u,v) := \int_\Om w_\e\nabla u\cdot \nabla v\df x+b\int_{\pt\Om} uv\df S  
\end{equation}
for all $u, v\in H_b^1(\Om;w_\e)$.  As in Subsection~\ref{S2.2}, the form operator
$\mcA_\e$ is bounded from $H_b^1(\Om;w_\e)$ to its dual, with operator norm at most one. Its $L^2(\Om)$ realization is defined by
\[
\begin{split}
	D(\mcA_\e)=\{u\in H^1(\Om):\ &\text{there exists }
	F\in L^2(\Om)\text{ such that}\\
	&a_\e(u,v)=(F,v)_{L^2(\Om)}
	\text{ for every }v\in H^1(\Om)\}.
\end{split}
\]
We set $\mcA_\e u=F$ for $u\in D(\mcA_\e)$. By uniform ellipticity for each fixed $\e>0$, the smoothness of $\pt\Om$, and standard Robin elliptic regularity,
\[
D(\mcA_\e)=\left\{u\in H^2(\Om):
w_\e\frac{\pt u}{\pt\nu}+bu=0
\text{ on }\pt\Om\right\}.
\]
No bound uniform in $\e$ for the $H^2$ norm is asserted.

Since the embedding $H_b^1(\Om;w_\e)=H^1(\Om)\hra L^2(\Om)$ is compact, the operator 
\begin{equation*}
	\mcA_\e \colon D(\mcA_\e)\s L^2(\Om)\ra L^2(\Om)
\end{equation*}
is bijective and self-adjoint with a compact, symmetric, and positive inverse $\mcA_\e^{-1} \colon L^2(\Om)\ra L^2(\Om)$. By the spectral theorem for compact symmetric operators (see \cite[Theorem 7 in Appendix D.6, p.~728]{Evans}), $\mcA_\e$ admits a sequence of positive eigenvalues
\begin{equation*}
	0<\la_1^\e\leq \la_2^\e\leq \la_3^\e\leq \cdots,  \text{ with } \lim_{n\ra\iy}\la_n^\e=+\iy,
\end{equation*}
and we denote by $\{\Phi_n^\e\}_{n\in\N} \s D(\mcA_\e)$ an orthonormal basis of $L^2(\Om)$ consisting of corresponding eigenfunctions, which satisfy the eigenvalue problem
\begin{equation}\label{06.25.15}
	\begin{cases}
		-\Div(w_\e\nabla \Phi_n^\e)=\la_n^\e\Phi_n^\e, &\text{in }\Om, \\
		w_\e\f{\pt \Phi_n^\e}{\pt \nu}+b\Phi_n^\e=0, &\text{on } \pt\Om,
	\end{cases}
\end{equation}
in the weak sense. Note that \eqref{06.25.15} is equivalent to 
\begin{equation}\label{06.25.16}
	(\Phi_n^\e, v)_{H_b^1(\Om;w_\e)}=\la_n^\e (\Phi_n^\e, v)_{L^2(\Om)}, \quad \text{for all } v\in H_b^1(\Om;w_\e). 
\end{equation}

Analogously to \eqref{12.06.1}-\eqref{12.06.2}, for any $\theta\geq 0$, we define the fractional power space
\begin{equation}\label{12.07.1}
	D(\mcA_\e^\theta)=\left\{u\in L^2(\Om)\colon \sum_{n=1}^\iy (\la_n^\e)^{2\theta}(u,\Phi_n^\e)_{L^2(\Om)}^2<+\iy\right\},
\end{equation}
endowed with the inner product and norm
\begin{equation}\label{12.07.2}
	(u,v)_{D(\mcA_\e^\theta)}=\sum_{n=1}^\iy (\la_n^\e)^{2\theta}(u,\Phi_n^\e)_{L^2(\Om)}(v,\Phi_n^\e)_{L^2(\Om)},\quad \|u\|_{D(\mcA_\e^\theta)}=(u,u)_{D(\mcA_\e^\theta)}^{\f{1}{2}},
\end{equation}
respectively. Clearly, $D(\mcA_\e^\theta)$ is a Hilbert space. Moreover, we have $D(\mcA_\e^0)=L^2(\Om)$, $D(\mcA_\e^{\f{1}{2}})=H_b^1(\Om;w_\e)$ (with equal norms), and $D(\mcA_\e^1)=D(\mcA_\e)$.

\subsection{Approximating equation}\label{S3.3}

Consider the following initial-boundary value problem:
\begin{equation}\label{06.25.13}
	\begin{cases}
		\pt_{tt}\vp_\e-\Div(w_\e\nabla\vp_\e)=f_\e, &\text{in }Q,\\
		w_\e\f{\pt\vp_\e}{\pt\nu}+b\vp_\e=-\be \pt_t\vp_\e, &\text{on }\Sigma, \\
		\vp_\e(0)=\vp_\e^0,  \pt_t\vp_\e(0)=\vp_\e^1, &\text{in }\Om, 
	\end{cases}
\end{equation}
where $f_\e\in L^2(Q)$, $\vp_\e^0\in H_b^1(\Om;w_\e)$, and $\vp_\e^1\in L^2(\Om)$. 

\begin{definition}\label{06.25.D1}
	Let $\e\in (0,R_0)$, $N\geq 2$, $\al\in (0,2)$, $\vp_\e^0\in H_b^1(\Om;w_\e)$, $\vp_\e^1\in L^2(\Om)$, and $f_\e\in L^2(Q)$. We say that a function
	\begin{equation*}
		\vp_\e\in L^2(0,T; H_b^1(\Om;w_\e))
	\end{equation*}
	satisfying
	\begin{equation*}
		\pt_t\vp_\e \in L^2(Q), \quad \pt_{tt}\vp_\e\in L^2(0,T; H_b^{-1}(\Om;w_\e)),  \text{ and }   \ga\vp_\e\in H^1(0,T; L^2(\pt\Om))
	\end{equation*}
	is a weak solution to \eqref{06.25.13} with respect to $(\vp_\e^0,\vp_\e^1,f_\e)$ if:
	\begin{enumerate}
		\item[(i)] For a.e.~$t\in [0,T]$ and all $v\in H_b^1(\Om;w_\e)$, 
		\begin{equation*}
			\lg \pt_{tt}\vp_\e(t), v\rg_{H_b^{-1}(\Om;w_\e),H_b^1(\Om;w_\e)}+a_\e(\vp_\e(t), v)+\int_{\pt\Om} \be\,\pt_t(\ga\vp_\e)(t)(\ga v)\df S=\int_\Om f_\e(t)v\df x.
		\end{equation*}
		
		\item[(ii)] $\vp_\e(0)=\vp_\e^0$ in $L^2(\Om)$ and $\pt_t\vp_\e(0)=\vp_\e^1$ in $H_b^{-1}(\Om;w_\e)$. 
	\end{enumerate}
\end{definition}

\begin{theorem}\label{06.25.T1}
	Let $\e\in (0,R_0)$, $N\geq 2$, $\al\in (0,2)$, $\vp_\e^0\in H_b^1(\Om;w_\e)$, $\vp_\e^1\in L^2(\Om)$, and $f_\e\in L^2(Q)$. Then there exists a unique weak solution 
	\begin{equation*}
		\vp_\e\in C([0,T]; H_b^1(\Om;w_\e)) \cap C^1([0,T]; L^2(\Om))
	\end{equation*}
	with 
	\begin{equation*}
		\pt_{tt}\vp_\e\in L^2(0,T; H_b^{-1}(\Om;w_\e))  \text{ and }  \ga\vp_\e\in H^1(0,T; L^2(\pt\Om))
	\end{equation*}
	to \eqref{06.25.13} with respect to $(\vp_\e^0,\vp_\e^1,f_\e)$. Moreover, the following energy estimate holds:
	\begin{equation}\label{06.25.17}
		\begin{split}
			&\max_{t\in [0,T]}\left(\|\pt_t\vp_\e(t)\|_{L^2(\Om)}^2+\|\vp_\e(t)\|_{H_b^1(\Om;w_\e)}^2\right) +\|\sqrt{\be}\,\pt_t(\ga\vp_\e)\|_{L^2(\Sigma)}^2\\
			&\leq C\left(\|\vp_\e^0\|_{H_b^1(\Om;w_\e)}^2+\|\vp_\e^1\|_{L^2(\Om)}^2+\|f_\e\|_{L^2(Q)}^2\right), 
		\end{split}
	\end{equation}
where the positive constant $C$ depends only on $N, \al, b, \Om$, and $T$ (and is independent of $\e$). Furthermore, define the approximate energy by
\begin{equation}\label{12.07.3}
	E_\e(t) = \f{1}{2}\left(\|\pt_t\vp_\e(t)\|_{L^2(\Om)}^2 + a_\e(\vp_\e(t),\vp_\e(t))\right),  \text{ for } t\in [0,T].
\end{equation}
Then the following energy identity holds for all $0\leq s\leq t\leq T$:
	\begin{equation}\label{12.07.4}
		E_\e(t) + \int_s^t\int_{\pt\Om}\be |\pt_\tau(\ga\vp_\e)(\tau)|^2\df S\df \tau = E_\e(s) + \int_s^t (f_\e(\tau),\pt_\tau\vp_\e(\tau))_{L^2(\Om)}\df \tau. 
	\end{equation}
\end{theorem}

We postpone the proof of this theorem to Section \ref{SA}.

\begin{proposition}\label{06.26.P1}
Let $\e\in (0,R_0)$, $N\geq 2$, $\al\in (0,2)$, $\vp_\e^0\in H_b^1(\Om;w_\e)$, $\vp_\e^1\in L^2(\Om)$, and $f_\e\in L^2(Q)$. Then a function
\begin{equation*}
	\vp_\e\in L^2(0,T; H_b^1(\Om;w_\e))
\end{equation*} 
with
\begin{equation*}
 \pt_t\vp_\e \in L^2(Q),   \quad  \pt_{tt}\vp_\e\in L^2(0,T; H_b^{-1}(\Om;w_\e)) \mbox{ and }  \ga\vp_\e \in H^1(0,T; L^2(\pt\Om))
\end{equation*}
is a weak solution to \eqref{06.25.13} corresponding to the data $(\vp_\e^0,\vp_\e^1,f_\e)$ if and only if it satisfies
	\begin{equation}\label{06.26.1}	
		\begin{split}
			&\iint_Q \vp_\e\pt_{tt}\psi\df x\df t+\int_0^T a_\e(\vp_\e(t), \psi(t))\df t+\iint_{\Sigma} \be\,\pt_t(\ga\vp_\e)(\ga\psi)\df S\df t\\
			&=\iint_Qf_\e\psi\df x\df t+\int_\Om \vp_\e^1\psi(0)\df x-\int_\Om \vp_\e^0\pt_t\psi(0)\df x,
		\end{split}
	\end{equation}
	for all $\psi\in C^\iy(\ol Q)$ with $\psi(T)=\pt_t\psi(T)=0$, where $a_\e(\cdot,\cdot)$ is defined in \eqref{06.26.2}. 
\end{proposition}

We postpone the proof of this proposition to Section \ref{SA}.

\subsection{Approximation of the original equation}\label{S3.4}
With the convention $w_0=w$, problem \eqref{06.25.13} at $\e=0$ is understood as problem \eqref{06.23.5}.

\begin{theorem}\label{06.26.T1}
Let $N\geq 2$, $\al\in (0,2)$, $\vp^0\in C^\iy(\ol\Om)$, $\vp^1\in L^2(\Om)$, and $f\in L^2(Q)$. For each $\e\in[0,R_0)$, let $\vp_\e$ denote the unique weak solution corresponding to the data $(\vp^0,\vp^1,f)$, with $\vp_0$ denoting the solution to \eqref{06.23.5}. Given any sequence of positive parameters tending to zero, there is a subsequence, still indexed by $\e$, along which the following convergences hold as $\e\to0^+$:
	\begin{equation}\label{06.26.3}
		\begin{split}
			\vp_\e 
			&\ra \vp_0  \text{ weakly star in } L^\iy(0,T; H_b^1(\Om;w)), \\
			\pt_t\vp_\e 
			&\ra \pt_t\vp_0  \text{ weakly star in } L^\iy(0,T; L^2(\Om)),\\
			\sqrt{\be}\,\pt_t(\ga\vp_\e) 
			&\ra \sqrt{\be}\,\pt_t(\ga\vp_0)  \text{ weakly in } L^2(\Sigma). 
		\end{split}
	\end{equation}
Along the same subsequence, $\vp_\e\to\vp_0$ strongly in $C([0,T];L^2(\Om))$.
\end{theorem}

\begin{proof}
	We prove this theorem in three steps. 
	
	{\it Step 1}.  Approximation.
	
Since $w_\e\leq M^\al$ on $\Om$, for every $\e\in(0,R_0)$ we have
\begin{equation*}
	\|\vp_\e^0\|_{H_b^1(\Om;w_\e)}^2=\int_\Om w_\e|\nabla \vp^0|^2\df x+b\int_{\pt\Om} (\vp^0)^2\df S\leq M^\al \int_\Om |\nabla \vp^0|^2\df x+b\int_{\pt\Om} (\vp^0)^2\df S, 
\end{equation*} 
and Theorem \ref{06.25.T1} gives
	\begin{equation}\label{06.26.11}
		\begin{split} 
			&\esssup_{t\in [0,T]}\left(\|\pt_t\vp_\e(t)\|_{L^2(\Om)}^2+\|\vp_\e(t)\|_{H_b^1(\Om;w_\e)}^2\right) +\|\sqrt{\be}\,\pt_t(\ga\vp_\e)\|_{L^2(\Sigma )}^2\\
			&\leq C\left(\|\vp_\e^0\|_{H_b^1(\Om;w_\e)}^2+\|\vp_\e^1\|_{L^2(\Om)}^2+\|f_\e\|_{L^2(Q)}^2\right)\\
			&\leq  C\left(\|\vp^0\|_{H_b^1(\Om)}^2+\|\vp^1\|_{L^2(\Om)}^2+\|f\|_{L^2(Q)}^2\right),  
		\end{split}
	\end{equation}
	where $\|\vp^0\|_{H_b^1(\Om)}^2:= \int_\Om |\nabla\vp^0|^2\df x+b\int_{\pt\Om} (\vp^0)^2\df S$, and the positive constants $C$ depend only on $N, \al, b, \Om$, and $T$. Note that for all $\e\in (0,R_0)$, we have 
	\begin{equation*}
		\int_\Om w|\nabla \vp_\e|^2 \df x\leq \int_\Om w_\e|\nabla \vp_\e|^2\df x, 
	\end{equation*}
	and hence 
	\begin{equation*}
		\begin{split}
			&\esssup_{t\in [0,T]}\left(\|\pt_t\vp_\e(t)\|_{L^2(\Om)}^2+\|\vp_\e(t)\|_{H_b^1(\Om;w)}^2\right) +\|\sqrt{\be}\,\pt_t(\ga\vp_\e)\|_{L^2(\Sigma )}^2\\ 
			&\leq  C\left(\|\vp^0\|_{H_b^1(\Om)}^2+\|\vp^1\|_{L^2(\Om)}^2+\|f\|_{L^2(Q)}^2\right),
		\end{split}
	\end{equation*}
where the positive constants $C$ depend only on $N, \al, b, \Om$, and $T$. After passing to a subsequence of the chosen parameter sequence, there exist
	\begin{equation}\label{06.26.4}
		\wt\vp\in L^\iy(0,T; H_b^1(\Om;w))  \text{ with }   \pt_t\wt \vp \in L^\iy(0,T; L^2(\Om)),   \text{ and }   g\in L^2(\Sigma), 
	\end{equation}
	such that, as $\e\ra 0^+$,
	\begin{equation}\label{06.26.5}
		\begin{split}
			\vp_\e 
			&\ra \wt\vp  \text{ weakly star in }L^\iy(0,T; H_b^1(\Om;w)), \\
			\pt_t\vp_\e 
			&\ra \pt_t\wt \vp \text{ weakly star in } L^\iy(0,T; L^2(\Om)), \\
			\sqrt{\be}\,\pt_t(\ga\vp_\e) 
			&\ra g  \text{  weakly in } L^2(\Sigma ). 
		\end{split}
	\end{equation}
	Moreover, 
	\begin{equation}\label{06.26.9}
		\ga\vp_\e \ra \ga\wt\vp  \text{ weakly in } L^2(\Sigma ),
	\end{equation}
	since the trace operator $\ga \colon H_b^1(\Om;w)\ra L^2(\pt\Om)$ is bounded and linear.

	{\it Step 2}. Proof that $\wt\vp=\vp_0$ and $g=\sqrt{\be}\,\pt_t(\ga\vp_0)$.
	 
	From Proposition \ref{06.26.P1}, we get
	\begin{equation}\label{06.26.6}
		\begin{split} 
			&\iint_Q\vp_\e\pt_{tt}\psi\df x\df t+\iint_Q w_\e \nabla\vp_\e\cdot \nabla\psi\df x\df t\\
			&\hspace{4.5mm}+b\iint_{\Sigma} (\ga\vp_\e)(\ga\psi)\df S\df t+\iint_{\Sigma } \be\,\pt_t(\ga\vp_\e)(\ga\psi)\df S\df t\\
			&=\iint_Q f \psi\df x\df t+\int_\Om \vp^1\psi(0)\df x-\int_\Om \vp^0\pt_t\psi(0)\df x, 
		\end{split} 
	\end{equation}
	for all $\psi\in C^\iy(\ol Q)$ with $\psi(T)=\pt_t\psi(T)=0$. Assuming for the moment that
	\begin{equation}\label{06.26.7}
		\iint_Q w_\e\nabla\vp_\e \cdot \nabla\psi\df x\df t\ra \iint_Q w\nabla\wt\vp\cdot \nabla\psi\df x\df t  \text{ as } \e\ra 0^+, 
	\end{equation}
	passing to the limit in \eqref{06.26.6} and using \eqref{06.26.5} and \eqref{06.26.9} yields
	\begin{equation}\label{06.26.8}
		\begin{split}
			&\iint_Q\wt \vp\pt_{tt}\psi\df x\df t+\iint_Q w \nabla \wt \vp\cdot \nabla\psi\df x\df t+b\iint_{\Sigma} (\ga\wt \vp)(\ga\psi)\df S\df t+\iint_{\Sigma } \sqrt{\be}\,g(\ga\psi)\df S\df t\\
			&=\iint_Q f \psi\df x\df t+\int_\Om \vp^1\psi(0)\df x-\int_\Om \vp^0\pt_t\psi(0)\df x. 
		\end{split}
	\end{equation}
	
	For any $h\in C_0^\iy(\Sigma )$, there exists $\Psi\in C^\iy(\ol Q)$ such that $\ga\Psi = h$ on $\Sigma$ and $\Psi(0)=\pt_t\Psi(0)=\Psi(T)=\pt_t\Psi(T)=0$. Testing \eqref{06.26.6} with $\psi=\Psi$ and integrating the last term on the left-hand side by parts in time, we get 
	\begin{equation*}
		\begin{split} 
		&\iint_Q\vp_\e\pt_{tt}\Psi\df x\df t+\iint_Q w_\e \nabla\vp_\e\cdot \nabla\Psi\df x\df t+b\iint_{\Sigma} (\ga\vp_\e) h\df S\df t-\iint_{\Sigma } \be(\ga\vp_\e)\pt_th \df S\df t\\
		&=\iint_Q f \Psi\df x\df t. 
		\end{split} 
	\end{equation*}
	Letting $\e\ra 0^+$ and applying \eqref{06.26.5}, \eqref{06.26.9}, and \eqref{06.26.7}, we obtain 
	\begin{equation*}
		\iint_Q\wt \vp\pt_{tt}\Psi\df x\df t+\iint_Q w \nabla \wt \vp\cdot \nabla\Psi\df x\df t+b\iint_{\Sigma} (\ga\wt \vp) h\df S\df t-\iint_{\Sigma } \be(\ga\wt \vp)\pt_th\df S\df t=\iint_Q f \Psi\df x\df t. 
	\end{equation*}
	Comparing this with \eqref{06.26.8} (for $\psi=\Psi$), we get
	\begin{equation*}
		\iint_{\Sigma} \sqrt{\be}\, g h\df S\df t=-\iint_{\Sigma } \be(\ga\wt\vp) \pt_th\df S\df t,   \text{ for all } h\in C_0^\iy(\Sigma). 
	\end{equation*}
Since $\be\in C^\iy(\pt\Om)$ and $\be\geq c_0>0$, taking $h=\be^{-1/2}\eta$ for $\eta\in C_0^\iy(\Sigma)$ gives $\pt_t(\sqrt{\be}\,\ga\wt\vp)=g$. Thus $\ga\wt\vp\in H^1(0,T;L^2(\pt\Om))$ and $g=\sqrt{\be}\,\pt_t(\ga\wt\vp)$.

Set $V=H_b^1(\Om;w)$. Define $F(t)\in V'$ by
\[
\langle F(t),v\rangle_{V',V}
=(f(t),v)_{L^2(\Om)}-a(\wt\vp(t),v)
-\int_{\pt\Om}\sqrt{\be}\,g(t)\ga v\df S,
\qquad v\in V.
\]
The form and trace bounds give $F\in L^2(0,T;V')$. Taking $\psi(x,t)=\eta(t)v(x)$ in \eqref{06.26.8}, first for $\eta\in C_0^\iy(0,T)$ and $v\in C^\iy(\ol\Om)$ and then using density in $V$, identifies $\pt_{tt}\wt\vp=F$ in $\mathcal D'(0,T;V')$. In particular, $\pt_{tt}\wt\vp\in L^2(0,T;V')$. All the regularity assumptions of Proposition~\ref{06.25.P1} are therefore satisfied. Substituting $g=\sqrt{\be}\,\pt_t(\ga\wt\vp)$ into \eqref{06.26.8} shows that $\wt\vp$ is the weak solution with data $(\vp^0,\vp^1,f)$. Uniqueness in Theorem~\ref{06.24.T1} gives $\wt\vp=\vp_0$.

	{\it Step 3}. Proof of \eqref{06.26.7} and strong convergence in $C([0,T]; L^2(\Om))$.

Since $w_\e = w$ on $\Om - B_\e$, we can decompose
\begin{equation*}
	\begin{split} 
		&\iint_Q w_\e\nabla\vp_\e\cdot\nabla\psi\df x\df t - \iint_Q w\nabla\wt\vp\cdot\nabla\psi\df x\df t\\
		&= \iint_{Q} w\nabla(\vp_\e - \wt\vp)\cdot\nabla\psi\df x\df t + \iint_{B_\e\ts(0,T)} (w_\e - w)\nabla\vp_\e\cdot\nabla\psi\df x\df t.
	\end{split} 
\end{equation*}
By \eqref{06.26.5}, the first term on the right-hand side converges to $0$ as $\e\ra 0^+$. Thus, to establish \eqref{06.26.7}, it suffices to show that
\begin{equation}\label{06.26.10}
	\iint_{B_\e\ts(0,T)}w_\e \nabla\vp_\e\cdot\nabla\psi\df x\df t\ra 0  \text{ and }   \iint_{B_\e\ts(0,T)} w\nabla\vp_\e\cdot \nabla\psi\df x\df t \ra 0   \text{ as } \e\ra 0^+. 
\end{equation}
Indeed, using $0 \leq w \leq w_\e \leq \e^\al$ on $B_\e$, the Cauchy-Schwarz inequality, and \eqref{06.26.11}, we have 
\begin{equation*}
	\begin{split}
		&\left|\iint_{B_\e\ts(0,T)}w_\e \nabla\vp_\e \cdot\nabla\psi\df x\df t\right|\\
		&\leq \left(\iint_{B_\e\ts(0,T)}w_\e|\nabla\vp_\e|^2\df x\df t\right)^{\f{1}{2}}\left(\iint_{B_\e\ts(0,T)} w_\e|\nabla\psi|^2\df x\df t\right)^{\f{1}{2}}\\
		&\leq \|\vp_\e\|_{L^2(0,T; H_b^1(\Om;w_\e))}\sqrt{T}\left(\sup_{(x,t)\in \ol Q} |\nabla\psi(x,t)|\right)|B(0,1)|^{\f{1}{2}}\e^{\f{N+\al}{2}}\ra 0,
	\end{split}
\end{equation*}
and 
\begin{equation*}
	\left|\iint_{B_\e\ts(0,T)}w \nabla \vp_\e \cdot\nabla\psi\df x\df t\right|\leq \| \vp_\e\|_{L^2(0,T; H_b^1(\Om;w))}\sqrt{T}\left(\sup_{(x,t)\in \ol Q} |\nabla\psi(x,t)|\right)|B(0,1)|^{\f{1}{2}}\e^{\f{N+\al}{2}}\ra 0 ,
\end{equation*}
as $\e\ra 0^+$. This establishes \eqref{06.26.10} and hence \eqref{06.26.7}.

	Finally, since $\{\vp_\e\}_{0<\e<R_0}$ is bounded in $L^\iy(0,T; H_b^1(\Om;w))$, $\{\pt_t\vp_\e\}_{0<\e<R_0}$ is bounded in $L^\iy(0,T; L^2(\Om))$, and the embedding $H_b^1(\Om;w) \hra L^2(\Om)$ is compact by Lemma~\ref{06.23.L2}, the Aubin--Lions compactness lemma (see, e.g., \cite[Corollary 4]{Simon}) implies that, up to a further subsequence, $\vp_\e \ra \wt\vp = \vp_0$ strongly in $C([0,T]; L^2(\Om))$ as $\e\ra 0^+$. This completes the proof of Theorem~\ref{06.26.T1}. 
\end{proof}

\section{Stabilization}\label{S4}

In this section, we prove uniform exponential energy decay estimates for the approximating systems and then pass to the limit as $\e\ra 0^+$ to obtain our main stabilization result, Theorem~\ref{06.29.T1}.

\subsection{Approximating equation}\label{S4.1}

Let $\e\in (0,R_0)$. In this subsection, all the hyperbolic equations under consideration are uniformly hyperbolic. Therefore, for sufficiently smooth initial data (satisfying the appropriate compatibility conditions), the corresponding solutions possess the requisite regularity to justify the integrations by parts carried out below. This stands in contrast to the degenerate case, where such formal calculations are not directly applicable.

Consider the following initial-boundary value problem:
\begin{equation}\label{06.26.12}
	\begin{cases}
		\pt_{tt}\vp_\e-\Div(w_\e\nabla\vp_\e)=0, &\mbox{in }\Om\ts (0,\iy),\\
		w_\e\f{\pt\vp_\e}{\pt\nu}+b\vp_\e=-\be \pt_t\vp_\e, &\mbox{on }\pt\Om\ts (0,\iy), \\
		\vp_\e(0)=\vp_\e^0, \pt_t\vp_\e(0)=\vp_\e^1, &\mbox{in }\Om, 
	\end{cases}
\end{equation}
where $\vp_\e^0\in H_b^1(\Om;w_\e)$ and $\vp_\e^1\in L^2(\Om)$. 

We define the energy associated with problem \eqref{06.26.12} by
\begin{equation}\label{06.26.13}
	E_\e(t)=\f{1}{2}\left[\int_\Om \left(|\pt_t\vp_\e|^2+w_\e\nabla \vp_\e\cdot\nabla \vp_\e\right)\df x+b\int_{\pt\Om} |\vp_\e|^2\df S\right]. 
\end{equation}

\begin{theorem}\label{06.26.T2}
	Let $N\ge2$, $\alpha\in (0,2)$, and $b>0$. Then there exist positive constants $C$ and $\omega$, depending only on $N, \al, b$, and $\Om$ (and independent of $\e$ and the initial data), such that for every $\e\in (0,R_0)$ and every initial pair $(\vp_\e^0, \vp_\e^1)\in H_b^1(\Om;w_\e)\ts L^2(\Om)$, the corresponding weak solution $\vp_\e$ to \eqref{06.26.12} satisfies
	\begin{equation}\label{06.26.14}
		E_\e(t)\le Ce^{-\omega t}E_\e(0), \text{ for all } t\ge 0. 
	\end{equation}
\end{theorem}

\begin{proof}
	For each $c>0$ and $\e\in [0,R_0]$, denote 
	\begin{equation*}
		a_{c,\e}(u,v)=\int_\Om w_\e\nabla u\cdot \nabla v\df x+c\int_{\pt\Om} (\ga u)(\ga v)\df S,  \text{ for all } u,v\in H_b^1(\Om;w_\e).
	\end{equation*}
	For a weak solution $\vp_\e$ to the homogeneous equation \eqref{06.26.12}, we set
	\begin{alignat*}{2}
		K(t)
		&=\int_\Om |\pt_t\vp_\e(t)|^2\df x, \quad &G(t)&=\int_\Om w_\e |\nabla \vp_\e(t)|^2\df x,\\
		R(t)
		&=\int_{\pt\Om} |(\ga \vp_\e)(t)|^2\df S, \quad &D(t)&=\int_{\pt\Om} \be \left|\pt_t(\ga\vp_\e)(t)\right|^2\df S,
	\end{alignat*}
	and define the modified energy functional
	\begin{equation}\label{12.07.5}
		E_{c, \e}(t)=\f{1}{2}\left(K(t)+G(t)+cR(t)\right),  \text{ for } t\geq 0. 
	\end{equation}
From \eqref{12.06.5} and \eqref{12.07.4}, with $f=0$ and $f_\e=0$, respectively, we obtain, for all $\e\in[0,R_0]$,
\begin{equation}\label{12.07.6}
E_{b,\e}(t)+\int_s^t D(\tau)\df \tau=E_{b,\e}(s),  \text{ for all } 0\leq s\leq t. 
\end{equation}
	
	We prove this theorem in five steps. 
	
	{\it Step 1}. Multiplier estimates for a small Robin coefficient $b_0$ (see \eqref{12.07.11}).
	 
	Define 
	\begin{equation*}
		I_1(t)=2\int_\Om (\pt_t\vp_\e)(x\cdot\nabla \vp_\e)\df x,\quad I_2(t)=\int_\Om (\pt_t\vp_\e)\vp_\e\df x. 
	\end{equation*}
	Assuming first that the initial data are sufficiently smooth (and satisfy the compatibility conditions), integrating by parts in space and time yields
	\begin{equation}\label{12.07.7}
		\begin{split}
			\f{\df}{\df t}I_1
			&=D-NK+\int_\Om \left((N-2)w_\e+x\cdot \nabla w_\e\right)|\nabla \vp_\e|^2\df x\\
			&\hspace{4.5mm}+2\int_{\pt\Om} w_\e\f{\pt\vp_\e}{\pt \nu}(x\cdot \nabla \vp_\e)\df S-\int_{\pt\Om} \be w_\e|\nabla \vp_\e|^2\df S, 
		\end{split}
	\end{equation}
	and 
	\begin{equation}\label{12.07.8}
		\f{\df}{\df t}I_2
		=K-G-bR-\int_{\pt\Om} \be [\pt_t(\ga\vp_\e)](\ga \vp_\e)\df S. 
	\end{equation}
	
On $\pt\Om$, since $w_\e=w$ and $w_\e\f{\pt\vp_\e}{\pt\nu}=-b\ga\vp_\e-\be\,\pt_t(\ga\vp_\e)$, applying Young's inequality to cancel the term $-\int_{\pt\Om} \be w_\e|\nabla\vp_\e|^2\df S$ and using $|x|^2 w^{-1} = |x|^{2-\al} \leq M^{2-\al}$ (since $\al \in (0,2)$), we see that the boundary contribution in \eqref{12.07.7} is bounded above by
	\begin{equation*}
		\int_{\pt\Om} (\be w)^{-1}|x|^2 \big(b(\ga \vp_\e)+\be\,\pt_t(\ga\vp_\e)\big)^2\df S\leq 2b^2c_0^{-1}M^{2-\al} R+2M^{2-\al}D. 
	\end{equation*}
	Similarly, by Young's inequality and $\be \leq M$ on $\pt\Om$, we have
	\begin{equation*}
		\left|\int_{\pt\Om} \be[\pt_t(\ga\vp_\e)](\ga\vp_\e)\df S\right|\leq \f{b}{2}R+\f{M}{2b}D. 
	\end{equation*}
By Remark~\ref{06.28.R1}, with $r=|x|$,
\[
x\cdot\nabla w_\e(x)
=\al\psi_\e(r)^{\al-1}r\psi_\e'(r)
\leq\al\psi_\e(r)^\al=\al w_\e(x).
\]
Substituting these estimates into \eqref{12.07.7} and \eqref{12.07.8} gives
	\begin{equation}\label{12.07.9}
		\begin{split}
			\f{\df}{\df t}I_1
			&\leq -NK+(N-2+\al)G+2b^2c_0^{-1}M^{2-\al}R+\left(1+2M^{2-\al}\right)D,\\
			\f{\df}{\df t}I_2
			&\leq K-G-\f{b}{2}R+\f{M}{2b}D. 
		\end{split}
	\end{equation} 
	Finally, by Lemma \ref{06.25.L1} and the inequality $|x|^2\leq M^{2-\al}w\leq M^{2-\al}w_\e$ on $\Om$, we obtain
	\begin{equation}\label{12.07.10} 
		|I_1(t)|+|I_2(t)|\leq CE_{b,\e}(t), 
	\end{equation}
	where the positive constant $C$ depends only on $N, \al, b$, and $\Om$ (and is independent of $\e$ and $t$).
	
	Fix
	\begin{equation}\label{12.07.11}
		0<b_0<\f{1}{4}(N-2+\al)c_0M^{\al-2},\quad \theta=N-1+\f{\al}{2},\quad d=\f{2-\al}{2}>0. 
	\end{equation}
	Since $N-2+\al<\theta<N$, we have 
	\begin{equation*}
		\ka=\f{\theta b_0}{2}-2b_0^2c_0^{-1}M^{2-\al}>0. 
	\end{equation*}
We now apply these estimates to the problem with Robin coefficient $b_0$. In the remainder of this step, $\vp_\e$ denotes the solution to that auxiliary problem. Set $J=I_1+\theta I_2$ and $L=E_{b_0,\e}+\de J$. Then \eqref{12.07.6}, \eqref{12.07.9}, and \eqref{12.07.11} give
	\begin{equation}\label{12.07.12}
		\f{\df}{\df t}L\leq -\left[1-\de \left(1+2M^{2-\al}+\theta \f{M}{2b_0}\right)\right]D-\de d(K+G)-\de\ka R. 
	\end{equation}
	Choosing $\de>0$ sufficiently small, from \eqref{12.07.10} and \eqref{12.07.11} we obtain 
	\begin{equation*}
		\f{1}{2}E_{b_0,\e}\leq L\leq \f{3}{2}E_{b_0,\e}, \text{ and }  1-\de\left(1+2M^{2-\al}+\theta \f{M}{2b_0}\right)\geq \f{1}{2}. 
	\end{equation*}
	Note that this choice of $\de$ is independent of $\e$. With $\mu=\min\{d, \f{\ka}{b_0}\}>0$, we get 
	\begin{equation*}
		\f{\df}{\df t}L\leq -2\de \mu E_{b_0,\e}\leq -\f{4}{3}\de\mu L. 
	\end{equation*}
	Integrating in time yields positive constants $C_0$ and $\om_0$, depending only on $N, \al, b_0$, and $\Om$ (and independent of $\e$ and the initial data), such that 
	\begin{equation}\label{12.07.13}
	 E_{b_0,\e}(t)\leq C_0e^{-\om_0t}E_{b_0,\e}(0),
	\quad t\geq0,\quad 0<\e\leq R_0.
	\end{equation} 
	By a standard density argument, \eqref{12.07.13} extends to all weak solutions with initial data in $H_{b_0}^1(\Om;w_\e)\ts L^2(\Om)$.  
	
	{\it Step 2}. A weak observability inequality for an arbitrary $b>0$.
	 
	Let $\theta$ and $d$ be defined in \eqref{12.07.11}. For $J=I_1+\theta I_2$, \eqref{12.07.9} gives 
	\begin{equation}\label{12.07.14}
		\f{\df}{\df t}J \leq -d(K+G)+\left(2b^2c_0^{-1}M^{2-\al}-\f{\theta b}{2}\right)R+\left(1+2M^{2-\al}+\theta\f{M}{2b}\right)D.
	\end{equation}
	From \eqref{12.07.10}, we obtain 
	\begin{equation*} 
		|J(t)|\leq CE_{b,\e}(t), 
	\end{equation*}
	where the positive constant $C$ depends only on $N, \al, b$, and $\Om$ (and is independent of $\e$ and $t$). Since $2dE_{b,\e}=d(K+G)+dbR$ (see \eqref{12.07.5}), integrating \eqref{12.07.14} over $(0,T)$ and dropping the nonpositive term $-\f{\theta b}{2}R$ yields
	\begin{equation*}
		\begin{split} 
			\int_0^TE_{b,\e}(t)\df t
			&\leq \f{C}{2d}\left(E_{b,\e}(0)+E_{b,\e}(T)\right)\\
			&\hspace{4.5mm}+\f{1}{2d}\left(1+2M^{2-\al}+\theta\f{M}{2b}\right) \int_0^T D(t)\df t+\f{1}{2d} \left(2b^2c_0^{-1}M^{2-\al}+db\right)\int_0^T R(t)\df t. 
		\end{split} 
	\end{equation*}
	Using \eqref{12.07.6} (which implies $E_{b,\e}(T)\leq E_{b,\e}(0)$ and $\int_0^T E_{b,\e}(t)\df t \geq T E_{b,\e}(0) - T\int_0^T D(t)\df t$), we obtain 
	\begin{equation*}
		\begin{split}
			\left(T-\f{C}{d}\right)E_{b,\e}(0)
			&\leq \left[T+\f{1}{2d}\left(1+2M^{2-\al}+\theta \f{M}{2b}\right)\right]\int_0^TD(t)\df t\\
			&\hspace{4.5mm} +\f{1}{2d}\left(2b^2c_0^{-1}M^{2-\al}+db\right)\int_0^TR(t)\df t. 
		\end{split}
	\end{equation*}
	Choose and fix $T>\f{C}{d}$ sufficiently large such that $C_0e^{-\om_0T}<1$ (see \eqref{12.07.13}). Then it follows that
	\begin{equation}\label{12.07.15}
		E_{b,\e}(0)\leq C\left(\int_0^TD(t)\df t+\int_0^TR(t)\df t\right), 
	\end{equation}
	where the positive constant $C$ depends only on $N, \al, b, \Om$, and $T$ (and is independent of $\e$).
	
{\it Step 3}.  Compactness with respect to the regularization parameter (see Theorem \ref{06.26.T1}). 
	
We record the limiting argument needed below. 
	
Fix $b>0$ and $T>0$. Let $\{\e_n\}_{n\in\N^*}\subset(0,R_0)$ converge to $\e_*\in[0,R_0]$, and let $\vp_{\e_n}$ be weak solutions to the homogeneous equation \eqref{06.26.12} with uniformly bounded initial energies $E_{b,\e_n}(0)\leq C_1$ for some constant $C_1>0$ independent of $n\in\N^*$. By the energy identity \eqref{12.07.6} and $w \leq w_{\e_n}$ on $\Om$, we have the uniform bounds
	\begin{equation*}
		\max_{t\in [0,T]}\left(\|\vp_{\e_n}(t)\|_{H_b^1(\Om;w)}^2+\|\pt_t\vp_{\e_n}(t)\|_{L^2(\Om)}^2\right)+\|\sqrt{\be}\,\pt_t(\ga\vp_{\e_n})\|_{L^2(\Sigma)}^2\leq CE_{b,\e_n}(0), 
	\end{equation*}
where the positive constant $C$ depends only on $N, \al, b$, and $\Om$. By the compact embedding $H_b^1(\Om;w)\hra L^2(\Om)$ (Lemma \ref{06.23.L2}) and equicontinuity in $C([0,T]; L^2(\Om))$, the Aubin-Lions lemma implies that, up to a subsequence, 
	\begin{equation}\label{12.07.18}
		\vp_{\e_n}\ra \vp_* \text{ strongly in } C([0,T]; L^2(\Om)).
	\end{equation}
Setting $U := \Om - \ol{B(0,R_0)}$, note that $\{\vp_{\e_n}\}_{n\in\N^*}$ is uniformly bounded in $L^\iy(0,T; H^1(U))$. Applying the multiplicative trace inequality on $U$,
	\begin{equation*}
		\|\ga v\|_{L^2(\pt\Om)}^2\leq C\|v\|_{L^2(U)}\|v\|_{H^1(U)},  \text{ for all } v\in H^1(U),
	\end{equation*}
	to the differences $\vp_{\e_n}(t) - \vp_*(t)$ and taking the maximum over $t\in [0,T]$, we deduce from \eqref{12.07.18} that
	\begin{equation}\label{12.07.19}
		\ga \vp_{\e_n}\ra \ga\vp_*  \text{ strongly in }C([0,T]; L^2(\pt\Om)). 
	\end{equation}
	Passing to a further subsequence, we also have $\pt_t(\ga\vp_{\e_n})\ra \pt_t(\ga\vp_*)$ weakly in $L^2(\Sigma)$. 
	
It is also useful to retain convergence of the states at each time. Using the weak formulation of \eqref{06.26.12} and the uniform upper bound $w_{\e_n}\leq M^\al$, we obtain, for a.e. $t\in[0,T]$,
	\begin{equation*}
		\|\pt_{tt} \vp_{\e_n}(t)\|_{[H^1(\Om)]'}\leq C\left([E_{b,\e_n}(0)]^{\f{1}{2}}+\|\sqrt{\be}\,\pt_t(\ga\vp_{\e_n})(t)\|_{L^2(\pt\Om)}\right). 
	\end{equation*}
	Consequently, $\{\pt_{tt}\vp_{\e_n}\}_{n\in\N^*}$ is bounded in $L^2(0,T; [H^1(\Om)]')$. Applying the scalar Arzel\`a-Ascoli theorem to $t \mapsto (\pt_t \vp_{\e_n}(t), v)_{L^2(\Om)}$ for $v$ ranging over a countable subset of $H^1(\Om)$ dense in $L^2(\Om)$, and combining this with the uniform $L^2(\Om)$ bound, we obtain (up to a further subsequence)
	\begin{equation}\label{12.07.20}
		\pt_t\vp_{\e_n}(t)\ra \pt_t\vp_*(t)  \text{ weakly in } L^2(\Om) \text{ for every } t\in [0,T]. 
	\end{equation}
	If $\e_*=0$, the displacements $\{\vp_{\e_n}(t)\}_{n\in\N^*}$ converge weakly in $H_b^1(\Om;w)$ to $\vp_*(t)$ at every $t\in [0,T]$, by \eqref{12.07.18} and their uniform $H_b^1(\Om;w)$ bound. If $\e_*>0$, the weights $w_{\e_n}$ share a common positive lower bound for sufficiently large $n$, and the same argument yields weak convergence in $H^1(\Om) = H_b^1(\Om;w_{\e_*})$ at every $t\in [0,T]$. In particular, the initial states $(\vp_{\e_n}(0), \pt_t\vp_{\e_n}(0))$ converge weakly to $(\vp_*(0), \pt_t\vp_*(0))$ in $H_b^1(\Om;w_{\e_*})\ts L^2(\Om)$. 
	
We next identify the equation satisfied by $\vp_*$, including its initial data, using the time-integrated variational characterization in Propositions~\ref{06.25.P1} and~\ref{06.26.P1}. For $\e_*>0$, uniform convergence $w_{\e_n} \ra w_{\e_*}$ in $C(\ol\Om)$ passes the gradient term to the limit. For $\e_*=0$, let $\zeta\in C^\iy(\ol Q)$ be a smooth space-time test function with $\zeta(T)=\pt_t\zeta(T)=0$; since $0 \leq \f{(w_{\e_n}-w)^2}{w_{\e_n}} \leq w_{\e_n} \leq \e_n^\al$ on $B_{\e_n}$, we have
	\begin{equation*}
		\begin{split}
			&\left|\int_0^T\int_{B_{\e_n}}(w_{\e_n}-w)\nabla \vp_{\e_n} \cdot \nabla\zeta \df x\df t\right| \\
			&\leq \left(\iint_Q w_{\e_n}|\nabla\vp_{\e_n}|^2\df x\df t\right)^{\f{1}{2}}\left(\int_0^T\int_{B_{\e_n}}\f{(w_{\e_n}-w)^2}{w_{\e_n}}|\nabla \zeta|^2\df x\df t\right)^{\f{1}{2}}\leq C\e_n^{\f{N+\al}{2}}\ra 0  \text{ as }n\ra\iy. 
		\end{split}
	\end{equation*}
The remaining gradient term passes to the limit by weak convergence in $L^2(0,T;H_b^1(\Om;w))$, while the boundary terms pass to the limit by \eqref{12.07.19} and the weak convergence of $\pt_t(\ga\vp_{\e_n})$ in $L^2(\Sigma)$.

Set $V_*=H_b^1(\Om;w_{\e_*})$ and $h_*=\pt_t(\ga\vp_*)\in L^2(\Sigma)$. Define $F_*(t)\in V_*'$ by
\[
\langle F_*(t),v\rangle_{V_*',V_*}
=-a_{b,\e_*}(\vp_*(t),v)
-\int_{\pt\Om}\be h_*(t)\ga v\df S,
\qquad v\in V_*.
\]
The energy and trace bounds imply $F_*\in L^2(0,T;V_*')$. Testing the limiting time-integrated identity with $\zeta(x,t)=\eta(t)v(x)$, where $\eta\in C_0^\iy(0,T)$, and using the density of $C^\iy(\ol\Om)$ in $V_*$ gives $\pt_{tt}\vp_*=F_*$ in $\mathcal D'(0,T;V_*')$. Consequently, $\pt_{tt}\vp_*\in L^2(0,T;V_*')$. We may therefore apply Proposition~\ref{06.25.P1} when $\e_*=0$, or Proposition~\ref{06.26.P1} when $\e_*>0$, including the endpoint version described in Section~\ref{S3}. Thus $\vp_*$ is the weak solution with weight $w_{\e_*}$, Robin coefficient $b$, and initial data $(\vp_*(0),\pt_t\vp_*(0))$.
	
Finally, weak lower semicontinuity at each time $t\in [0,T]$, together with \eqref{12.07.20}, yields
	\begin{equation}\label{12.07.21}
		E_{b,\e_*}(t)\leq \liminf_{n\ra\iy} E_{b,\e_n}(t),  \text{ for all } t\in [0,T]. 
	\end{equation}
	Indeed, for $\e_*=0$, this follows from $w_{\e_n}\geq w$ on $\Om$; for $\e_*>0$, it follows from the uniform convergence $w_{\e_n}\ra w_{\e_*}$ on $\Om$ and the uniform $H^1(\Om)$ bound of $\{\vp_{\e_n}(t)\}_{n\in\N^*}$. Note that this argument requires no uniform bound on $\pt_{tt}\vp_{\e_n}$ in $H_b^{-1}(\Om;w)$.
	
	We now extend \eqref{12.07.13} to $\e=0$. Take $\vp^0\in C^\iy(\ol\Om)$ and $\vp^1\in L^2(\Om)$, and use these same initial data for a sequence $\e_n\ra 0^+$. The preceding argument and uniqueness identify the limit with the weak solution for $w$. Moreover, 
	\begin{equation*}
		E_{b_0,\e_n}(0)-E_{b_0,0}(0)=\f{1}{2}\int_{B_{\e_n}}(w_{\e_n}-w)|\nabla\vp^0|^2\df x\ra 0  \text{ as } n\ra\iy. 
	\end{equation*}
	Combining \eqref{12.07.13} with \eqref{12.07.21} (applied with $b_0$ in place of $b$) proves the same decay bound at $\e=0$ for these smooth data. The density of $C^\iy(\ol\Om)$ in $H_{b_0}^1(\Om;w)$ together with the energy identity for differences extends it to arbitrary initial data in $H_{b_0}^1(\Om;w)\ts L^2(\Om)$. Thus, \eqref{12.07.13} is valid for all $\e\in [0,R_0]$.

	{\it Step 4}.  Removal of the boundary displacement term.
		
	We prove that there exists a positive constant $C_{\rm o}$, depending only on $N, \al, b$, and $\Om$ (and independent of $\e$), such that 
	\begin{equation}\label{12.07.16}
		E_{b,\e}(0)\leq C_{\rm o}\int_0^T D_\e(t)\df t,  \text{ for all } \e\in (0,R_0),
	\end{equation}
	where $D_\e(t) := \int_{\pt\Om} \be \left|\pt_t(\ga\vp_\e)(t)\right|^2\df S$.
	
Suppose, for a contradiction, that there are a sequence $\{\e_n\}_{n\in\N}\subset(0,R_0)$ and corresponding weak solutions $\vp_{\e_n}$ to \eqref{06.26.12} such that
\begin{equation}\label{12.07.17}
 E_{b,\e_n}(0)=1, \text{ and }  \iint_\Sigma \be |\pt_t(\ga\vp_{\e_n})|^2\df S\df t\ra 0  \text{ as } n\ra\iy. 
\end{equation}
Up to a subsequence, $\e_n\to\e_*\in[0,R_0]$ as $n\to\infty$. By Step 3 (passing to a further subsequence if necessary), there exists a weak solution $\vp_{\e_*}$ corresponding to the coefficient $b$ and weight $w_{\e_*}$ such that $\ga\vp_{\e_n}\ra \ga\vp_{\e_*}$ strongly in $C([0,T]; L^2(\pt\Om))$ and $\pt_t(\ga\vp_{\e_n})\ra \pt_t(\ga\vp_{\e_*})$ weakly in $L^2(\Sigma)$. Since $\pt_t(\ga\vp_{\e_n})\ra 0$ strongly in $L^2(\Sigma)$, the limit satisfies 
	\begin{equation*}
		\pt_t(\ga\vp_{\e_*})=0  \text{ on } \Sigma,  \text{ so that } \ga \vp_{\e_*}(t) = \ga\vp_{\e_*}(0) \in L^2(\pt\Om) \text{ is independent of } t\in [0,T]. 
	\end{equation*}
By the Lax-Milgram theorem and the Poincar\'e inequality in Lemma \ref{06.23.L3} when $\e_*=0$ or Lemma \ref{06.25.L1} when $\e_*>0$, applied with Robin coefficient $b_0$, there is a unique time-independent function $p\in H_b^1(\Om;w_{\e_*})$ such that
\begin{equation}\label{12.07.22}
a_{b_0, \e_*}(p,v)=(b_0-b)\int_{\pt\Om} (\ga\vp_{\e_*})(0) (\ga v)\df S,  \text{ for all } v\in H_b^1(\Om;w_{\e_*}). 
\end{equation}
Set $z(t) = \vp_{\e_*}(t) - p$. Since $p$ is independent of $t$ and $\ga\vp_{\e_*}(t) = \ga\vp_{\e_*}(0)$, subtracting \eqref{12.07.22} from the weak formulation satisfied by $\vp_{\e_*}$ yields
\begin{equation*}
\lg \pt_{tt} z(t), v\rg + a_{b_0,\e_*}(z(t),v) + \int_{\pt\Om} \be [\pt_t(\ga z)(t)](\ga v)\df S = 0,  \text{ for all } v\in H_{b_0}^1(\Om;w_{\e_*}),
\end{equation*}
with $\pt_t(\ga z) = \pt_t(\ga\vp_{\e_*}) = 0$ on $\Sigma$. Thus $z$ solves the homogeneous problem with Robin coefficient $b_0$, weight $w_{\e_*}$, and zero boundary dissipation. Define its energy by
\[
\mathcal E_z(t)
=\frac12\left(
\|\pt_t z(t)\|_{L^2(\Om)}^2
+a_{b_0,\e_*}(z(t),z(t))\right).
\]
By Step 3, the decay estimate \eqref{12.07.13} is valid also at $\e_*=0$. Applying that estimate and the energy identity to $z$, we obtain
\[
\mathcal E_z(0)=\mathcal E_z(T)
\leq C_0e^{-\om_0T}\mathcal E_z(0).
\]
Since $C_0e^{-\om_0T}<1$, we have $\mathcal E_z(0)=0$, and hence $z=0$. Therefore, $\vp_{\e_*}=p$ is independent of time. Substituting $\vp_{\e_*}=p$ into the weak formulation of $\vp_{\e_*}$ (with $\pt_{tt}p=0$ and $\pt_t(\ga p)=0$) yields $a_{b,\e_*}(p,v)=0$ for all $v\in H_b^1(\Om;w_{\e_*})$. Taking $v=p$ and using the corresponding Poincar\'e inequality with Robin coefficient $b$, we conclude that $p=\vp_{\e_*}=0$.
	
On the other hand, since $\ga\vp_{\e_n}\ra \ga\vp_{\e_*}=0$ strongly in $C([0,T]; L^2(\pt\Om))$, applying \eqref{12.07.15} and \eqref{12.07.17} yields
	\begin{equation*}
		1 = E_{b,\e_n}(0) \leq C\left(\int_0^T D_{\e_n}(t)\df t+\int_0^T\|\ga\vp_{\e_n}(t)\|_{L^2(\pt\Om)}^2\df t\right)\ra 0  \text{ as } n\ra\iy,
	\end{equation*}
	which is a contradiction. This proves \eqref{12.07.16}.

	{\it Step 5}. Proof of \eqref{06.26.14}.
	
	Increase $C_{\rm o}$, if necessary, so that $C_{\rm o}\geq 2$, and set $\rho=1-C_{\rm o}^{-1}\in [\f{1}{2},1)$. Combining the energy identity \eqref{12.07.6} with \eqref{12.07.16} gives 
	\begin{equation*}
		E_{b,\e}(T) = E_{b,\e}(0) - \int_0^T D_\e(t)\df t \leq (1 - C_{\rm o}^{-1})E_{b,\e}(0) = \rho E_{b,\e}(0). 
	\end{equation*}
By time-translation invariance, we can apply this estimate successively on $[kT,(k+1)T]$ for $k=0,1,2,\ldots$. Since $E_{b,\e}$ is nonincreasing, we obtain, for all $t\geq0$,
	\begin{equation*}
		E_{b,\e}(t)\leq \rho^{\lfloor \f{t}{T}\rfloor}E_{b,\e}(0) \leq \rho^{\f{t}{T}-1}E_{b,\e}(0) = \rho^{-1}e^{-\f{|\log \rho|}{T}t} E_{b,\e}(0),
	\end{equation*}
	where $\lfloor a\rfloor$ denotes the largest integer less than or equal to $a$. Since $E_\e(t) = E_{b,\e}(t)$, this establishes \eqref{06.26.14} with $C=\rho^{-1}$ and $\om=\f{|\log \rho|}{T}$, completing the proof of Theorem \ref{06.26.T2}.  
\end{proof}

\begin{remark}\label{12.07.R1}
The coefficient $b > 0$ is arbitrary but fixed. The constants $C$ and $\omega$ in \eqref{06.26.14} may depend on $b$. No uniformity as $b\downarrow 0$ or $b\ra\iy$ is asserted. The small coefficient $b_0$ is used solely to define an auxiliary problem in the proof. Moreover, the same exponential decay estimate for the given $b$ also holds for the degenerate weight $w$, by Step 3 of the proof of Theorem \ref{06.26.T2}, the convergence of the initial energies for smooth initial displacements, and a standard density argument in $H_b^1(\Om;w)\ts L^2(\Om)$. 
\end{remark}

\subsection{Exponential stabilization of the original problem}\label{S4.2}
\begin{theorem}\label{06.29.T1}
	Let $N\ge 2$, $\alpha\in (0,2)$, and $b>0$. Then there exist positive constants $C$ and $\omega$, depending only on $N, \al, b$, and $\Om$, such that for every initial pair $(\vp^0, \vp^1)\in H_b^1(\Om;w)\ts L^2(\Om)$, the corresponding weak solution $\vp$ to \eqref{06.23.1} satisfies
	\begin{equation}\label{06.29.3}
		E(t)\le Ce^{-\omega t}E(0),  \text{ for all } t\ge 0,
	\end{equation}
	where 
	\begin{equation}\label{06.29.4}
		E(t)=\f{1}{2}\int_\Om \left[(\pt_t\vp(t))^2+w|\nabla\vp(t)|^2\right]\df x+\f{1}{2}b\int_{\pt\Om} |\ga\vp(t)|^2\df S, \text{ for } t\ge 0.
	\end{equation}
\end{theorem}

\begin{proof}
	We prove this theorem in two steps. 
	
	{\it Step 1}.  Smooth initial data.
	
	First assume that $\vp^0, \vp^1\in C^\iy(\ol\Om)$. For each $\e\in [0,R_0)$, let $\vp_\e$ be the unique weak solution to \eqref{06.26.12} (i.e., \eqref{06.25.13} with $f_\e=0$) corresponding to $(\vp_\e^0=\vp^0,\vp_\e^1=\vp^1)$. By Theorem \ref{06.26.T2}, for all $\e\in (0,R_0)$, we have
	\begin{equation*}
		E_\e(t)\leq C e^{-\om t}E_\e(0),  \text{ for all } t\geq 0,
	\end{equation*}
	where $C, \om > 0$ depend only on $N, \al, b$, and $\Om$ (and are independent of $\e$). Moreover, since $\vp^0\in C^\iy(\ol\Om)$, we have
	\begin{equation*}
		\lim_{\e\ra 0^+} E_\e(0) = \lim_{\e\ra 0^+} \left(E(0) + \f{1}{2}\int_{B_\e}(w_\e - w)|\nabla\vp^0|^2\df x\right) = E(0).
	\end{equation*}
Fix $t\geq0$ and choose a sequence $\e_n\to0^+$. After passing to the subsequence provided by Step 3 of the proof of Theorem~\ref{06.26.T2}, uniqueness identifies the limit with $\vp$. By \eqref{12.07.21}, applied with $\e_*=0$,
\[
E(t)\leq\liminf_{n\to\infty}E_{\e_n}(t)
\leq\liminf_{n\to\infty}Ce^{-\om t}E_{\e_n}(0)
=Ce^{-\om t}E(0).
\]
Since $t\geq0$ was arbitrary, the estimate holds for every $t\geq0$.
	
	{\it Step 2}. General initial data.
	 
	Now let $\vp^0\in H_b^1(\Om;w)$ and $\vp^1\in L^2(\Om)$. Choose sequences $\{\vp_n^0\}_{n\in\N}, \{\vp_n^1\}_{n\in\N}\s C^\iy(\ol\Om)$ such that 
	\begin{equation*}
		\vp_n^0\ra \vp^0  \text{ strongly in  }H_b^1(\Om;w), \text{ and }   \vp_n^1\ra \vp^1  \text{ strongly in }L^2(\Om). 
	\end{equation*}
	Let $\vp_n$ be the weak solution to \eqref{06.23.5} with respect to $(\vp_n^0,\vp_n^1, 0)$. By linearity and the energy identity \eqref{12.06.5}, we have for all $t\geq 0$,
	\begin{equation*}
		\|\pt_t(\vp_n(t)-\vp(t))\|_{L^2(\Om)}^2+\|\vp_n(t)-\vp(t)\|_{H_b^1(\Om;w)}^2 \leq \|\vp_n^0-\vp^0\|_{H_b^1(\Om;w)}^2+\|\vp_n^1-\vp^1\|_{L^2(\Om)}^2.
	\end{equation*}
	In particular, denoting by $E_n(t)$ the energy functional \eqref{06.29.4} associated with $\vp_n$, it follows that $\lim_{n\ra\iy}E_n(t) = E(t)$ for every $t\geq 0$. By Step 1, $E_n(t)\leq Ce^{-\om t}E_n(0)$ for all $t\geq 0$ and $n\in\N$, where $C, \om > 0$ are independent of $n$. Passing to the limit as $n\ra\iy$, we obtain
	\begin{equation*}
		E(t)=\lim_{n\ra\iy}E_n(t)\leq \lim_{n\ra\iy} Ce^{-\om t}E_n(0)=Ce^{-\om t}E(0),  \text{ for all } t\geq 0. 
	\end{equation*}
	This proves \eqref{06.29.3} and completes the proof of Theorem \ref{06.29.T1}. 
\end{proof}

\appendix
\section{Well-posedness and variational characterizations}\label{SA}
This appendix is devoted to the proofs of the well-posedness and variational characterization results stated earlier, namely Theorems~\ref{06.24.T1} and~\ref{06.25.T1} and Propositions~\ref{06.25.P1} and~\ref{06.26.P1}.

\begin{proof}[Proof of Theorem \ref{06.24.T1}]
We proceed in nine steps.
	
	{\it Step 1}. Galerkin method. 
	
	Let $m\in\N$. Set 
	\begin{equation}\label{06.24.3}
		\begin{split}
			\vp^m(x,t)=\sum_{n=1}^m \vp_n^m(t)\Phi_n(x), \quad f^m(x,t)=\sum_{n=1}^m f_n^m(t)\Phi_n(x), 
		\end{split}
	\end{equation}
where the coefficient functions $\vp_n^m$, $n=1,\ldots,m$, solve the following system of ordinary differential equations:
	\begin{equation}\label{06.24.4}
		\begin{split}
			(\vp_n^m)''+\la_n\vp_n^m+\sum_{i=1}^m (\vp_i^m)'B(\Phi_i,\Phi_n)=f_n^m(t), \ n=1,\cdots, m,
		\end{split}
	\end{equation}
	with initial data 
	\begin{equation}\label{06.24.5}
		\begin{split}
			\vp_n^m(0)=(\vp^0, \Phi_n)_{L^2(\Om)},\quad (\vp_n^m)'(0)=(\vp^1, \Phi_n)_{L^2(\Om)}, 
		\end{split}
	\end{equation}
where $\Phi_n$ is defined by \eqref{06.23.3}, $B$ is defined by \eqref{12.06.3}, and
	\begin{equation}\label{06.24.6}
		\begin{split}
			f_n^m(t)=(f(t), \Phi_n)_{L^2(\Om)}. 
		\end{split}
	\end{equation}
	Note that the equation \eqref{06.24.4} is equivalent to 
	\begin{equation}\label{06.24.7}
		\begin{split}
			(\pt_{tt}\vp^m, \Phi_n)_{L^2(\Om)}+a(\vp^m, \Phi_n)+B(\pt_t\vp^m, \Phi_n)=(f^m,\Phi_n)_{L^2(\Om)}, \ n=1,\cdots, m, 
		\end{split}
	\end{equation}
where $a(u,v)$ is defined in \eqref{12.06.9}.  In other words, let $P_m$ be the $L^2(\Om)$-orthogonal projection onto $V_m=\Span\{\Phi_1,\ldots,\Phi_m\}$. For $F\in H_b^{-1}(\Om;w)$, define $P_m'F$ by
	\[
	\langle P_m'F,v\rangle=\langle F,P_mv\rangle,
	\qquad v\in H_b^1(\Om;w).
	\]
We use the same notation $B$ for the operator given by
	\[
	\langle Bu,v\rangle
	=\int_{\pt\Om}\be(\ga u)(\ga v)\df S,
	\qquad u,v\in H_b^1(\Om;w).
	\]
	Then the Galerkin equation is
	\begin{equation}\label{06.25.3}
		\pt_{tt}\vp^m+\mcA\vp^m+P_m'B\pt_t\vp^m=f^m
		\quad\hbox{in }H_b^{-1}(\Om;w).
	\end{equation}
	Equivalently, for every $v\in H_b^1(\Om;w)$,
	\[
	(\pt_{tt}\vp^m,v)_{L^2(\Om)}
	+a(\vp^m,v)+B(\pt_t\vp^m,P_mv)
	=(f^m,v)_{L^2(\Om)}.
	\]
Here $\mcA$ denotes the form operator defined in \eqref{12.06.9}; the damping term is projected. This identity does not assert the unprojected equation in the whole dual space.
	
Standard theory for linear ordinary differential equations yields a unique solution $(\vp_1^m,\ldots,\vp_m^m)$ to \eqref{06.24.4} with initial conditions \eqref{06.24.5}.
	
	{\it Step 2}. Energy estimate. 
	
Multiplying both sides of \eqref{06.24.7} by $(\vp_n^m)'(t)$ and summing over $n=1,\ldots,m$, we obtain
	\begin{equation*}
		\begin{split}
			(\pt_{tt}\vp^m, \pt_t\vp^m)_{L^2(\Om)}+a(\vp^m, \pt_t\vp^m)+B(\pt_t\vp^m, \pt_t\vp^m)=(f, \pt_t\vp^m)_{L^2(\Om)}. 
		\end{split}
	\end{equation*}
Note that 
\[
(\pt_{tt}\vp^m,\pt_t\vp^m)_{L^2(\Om)}
=\frac12\frac{\df}{\df t}
\|\pt_t\vp^m\|_{L^2(\Om)}^2.
\]
Since $a$ is a symmetric bilinear form, \eqref{06.23.4} yields
	\begin{equation*}
		\begin{split}
			a(\vp^m, \pt_t\vp^m)
			&=a\left(\sum_{n=1}^m \vp_n^m(t) \Phi_n(x), \sum_{i=1}^m (\vp_i^m)'(t)\Phi_i(x)\right)=\sum_{n,i=1}^m \vp_n^m(t)(\vp_i^m)'(t) a(\Phi_n, \Phi_i)\\
			&=\sum_{n,i=1}^m \vp_n^m(\vp_i^m)'\la_n\de_{ni}=\f{1}{2}\f{\df}{\df t}\sum_{n=1}^m (\vp_n^m)^2a(\Phi_n,\Phi_n)=\f{1}{2}\f{\df}{\df t}a(\vp^m,\vp^m), 
		\end{split}
	\end{equation*}
	and hence 
	\begin{equation}\label{06.24.8}
		\begin{split}
			\f{1}{2}\f{\df}{\df t}\left(\|\pt_t\vp^m\|_{L^2(\Om)}^2+a(\vp^m,\vp^m)\right)+B(\pt_t\vp^m,\pt_t\vp^m)\leq \f{1}{2}\|f\|_{L^2(\Om)}^2+\f{1}{2}\|\pt_t\vp^m\|_{L^2(\Om)}^2.
		\end{split}
	\end{equation}
By Gronwall's inequality, we obtain
\[
\begin{aligned}
	&\|\pt_t\vp^m(t)\|_{L^2(\Om)}^2+a(\vp^m(t),\vp^m(t))\\
	&\leq e^t\left(
	\|\pt_t\vp^m(0)\|_{L^2(\Om)}^2
	+a(\vp^m(0),\vp^m(0))
	+\int_0^t\|f(\tau)\|_{L^2(\Om)}^2\df\tau\right),
\end{aligned}
\]
	for all $t\in [0,T]$. This shows that 
	\begin{equation}\label{06.24.9}
		\begin{split}
		&\esssup_{t\in [0,T]}\left(\|\pt_t\vp^m\|_{L^2(\Om)}^2+a(\vp^m,\vp^m)\right)\leq e^T\left(\|\vp^0\|_{H_b^1(\Om;w)}^2+\|\vp^1\|_{L^2(\Om)}^2+\|f\|_{L^2(Q)}^2\right),
		\end{split}
	\end{equation}
by \eqref{06.24.5}. Define
\[
E_m(t)=\frac12\left(
\|\pt_t\vp^m(t)\|_{L^2(\Om)}^2
+a(\vp^m(t),\vp^m(t))\right).
\]
Integrating \eqref{06.24.8} over $(0,T)$ and using \eqref{06.24.9}, we obtain
	\begin{equation}\label{06.24.10}
		\begin{split}
			E_m(T)+\iint_{\Sigma} \be (\pt_t\vp^m)^2\df S\df t
			&=E_m(T)+\int_0^TB(\pt_t\vp^m,\pt_t\vp^m)\df t\\
			&\leq E_m(0)+ \f{1}{2}\|f\|_{L^2(Q)}^2+\f{1}{2}\int_0^T\|\pt_t\vp^m\|_{L^2(\Om)}^2\df t\\
			&\leq \left(1+\f{T}{2}\right)e^T \left(\|\vp^0\|_{H_b^1(\Om;w)}^2+\|\vp^1\|_{L^2(\Om)}^2+\|f\|_{L^2(Q)}^2\right). 
		\end{split}
	\end{equation}
Moreover, when $f=0$, the exact energy identity obtained before applying Young's inequality in \eqref{06.24.8} yields
\begin{equation}\label{06.24.11}
	\begin{split}
		E_m(T)+\int_0^TB(\pt_t\vp^m, \pt_t\vp^m)\df t\leq E_m(0)\leq \f{1}{2}\left(\|\vp^0\|_{H_b^1(\Om;w)}^2+\|\vp^1\|_{L^2(\Om)}^2\right).  
	\end{split}
\end{equation}

	{\it Step 3}. Estimate for $\pt_{tt}\vp^m$.
	
Let $v\in H_b^1(\Om;w)$ with $\|v\|_{H_b^1(\Om;w)}\leq 1$. Write $v=v^1+v^2$, where $v^1 = \sum_{n=1}^m (v,\Phi_n)_{L^2(\Om)}\Phi_n \in \Span\{\Phi_n\}_{n=1}^m$ and $v^2 = v - v^1$ satisfies $(v^2, \Phi_n)_{L^2(\Om)} = 0$ for all $n=1,\ldots, m$. By \eqref{06.23.4}, we also have $(v^2, \Phi_n)_{H_b^1(\Om;w)} = 0$ for $n=1,\ldots,m$, which implies $\|v^1\|_{H_b^1(\Om;w)} \leq \|v\|_{H_b^1(\Om;w)} \leq 1$. 
	
	Using \eqref{12.06.7}, \eqref{06.24.7}, and Lemma \ref{06.23.L3}, we compute
	\begin{equation*}
		\begin{split}
			&\lg \pt_{tt}\vp^m, v\rg_{H_b^{-1}(\Om;w),H_b^1(\Om;w)}\\
			&=(\pt_{tt}\vp^m, v)_{L^2(\Om)}=(\pt_{tt}\vp^m, v^1)_{L^2(\Om)}=(f,v^1)_{L^2(\Om)}-B(\pt_t\vp^m, v^1)-a(\vp^m, v^1)\\
			&\leq \|f(t)\|_{L^2(\Om)}\|v^1\|_{L^2(\Om)}+\left[B(\pt_t\vp^m, \pt_t\vp^m)\right]^{\f{1}{2}}\left[ B(v^1,v^1)\right]^{\f{1}{2}}+\|\vp^m\|_{H_b^1(\Om;w)}\|v^1\|_{H_b^1(\Om;w)}\\
			&\leq C\|f(t)\|_{L^2(\Om)}+\left(b^{-1}\|\be\|_{L^\iy(\pt\Om)}\right)^{\f{1}{2}}\left[B(\pt_t\vp^m, \pt_t\vp^m)\right]^{\f{1}{2}}+\|\vp^m\|_{H_b^1(\Om;w)}, 
		\end{split}
	\end{equation*}
	and similarly for $-v$, so that $\|\pt_{tt}\vp^m(t)\|_{H_b^{-1}(\Om;w)}$ is bounded by the right-hand side above. Squaring and integrating over $(0,T)$, together with \eqref{06.24.9} and \eqref{06.24.10}, we obtain
	\begin{equation}\label{06.24.12}
		\int_0^T\|\pt_{tt}\vp^m(t)\|_{H_b^{-1}(\Om;w)}^2\df t\leq C\left(\|\vp^0\|_{H_b^1(\Om;w)}^2+\|\vp^1\|_{L^2(\Om)}^2+\|f\|_{L^2(Q)}^2\right), 
	\end{equation}
	where the positive constant $C$ depends only on $N, \al, b, \Om$, and $T$.

	{\it Step 4}. Weak convergence.
	
	From \eqref{06.24.9}, \eqref{06.24.10}, and \eqref{06.24.12}, there exist a subsequence of $\{\vp^m\}_{m\in\N}$ (still denoted by $\{\vp^m\}_{m\in\N}$ for simplicity) and functions
	\begin{equation}\label{06.24.13}
		\wh \vp\in L^\iy(0,T; H_b^1(\Om;w)),  \text{ with }   \pt_t\wh\vp \in L^\iy(0,T; L^2(\Om)), \quad \pt_{tt}\wh \vp \in L^2(0,T; H_b^{-1}(\Om;w)),
	\end{equation}
	and $g\in L^2(\Sigma)$ such that, as $m\ra \iy$,
	\begin{equation}\label{06.24.14}
		\begin{split}
			\vp^m 
			&\ra \wh \vp   \text{ weakly star in } L^\iy(0,T; H_b^1(\Om;w)), \\
			\pt_t\vp^m
			&\ra \pt_t\wh \vp  \text{ weakly star in } L^\iy(0,T; L^2(\Om)), \\
			\pt_{tt}\vp^m 
			&\ra \pt_{tt}\wh \vp   \text{ weakly in } L^2(0,T; H_b^{-1}(\Om;w)), \\
			\sqrt{\be}\,\pt_t(\ga\vp^m)
			&\ra g  \text{ weakly in } L^2(\Sigma). 
		\end{split}
	\end{equation}
	By the weak (and weak-star) lower semicontinuity of norms, we deduce from \eqref{06.24.9} and \eqref{06.24.10} that
	\begin{equation}\label{06.24.15}
		\begin{split}
			&\esssup_{t\in [0,T]}\left(\|\wh\vp(t)\|_{H_b^1(\Om;w)}^2+\|\pt_t\wh\vp(t)\|_{L^2(\Om)}^2\right)+\iint_{\Sigma} g^2\df S\df t\\
			&\leq C\left(\|\vp^0\|_{H_b^1(\Om;w)}^2+\|\vp^1\|_{L^2(\Om)}^2+\|f\|_{L^2(Q)}^2\right), 
		\end{split}
	\end{equation}
	where the positive constant $C$ depends only on $N, \al, b, \Om$, and $T$. Furthermore, since $\wh\vp \in H^1(0,T; L^2(\Om))$ and $\pt_t\wh\vp \in H^1(0,T; H_b^{-1}(\Om;w))$, it follows that
	\begin{equation}\label{06.24.16}
		\wh\vp \in C([0,T]; L^2(\Om))  \text{ and }   \pt_t\wh \vp\in C([0,T]; H_b^{-1}(\Om;w)). 
	\end{equation}
	
	{\it Step 5}. Proof that $g=\sqrt{\be}\,\pt_t(\ga\wh\vp)$. 
	
	On $U := \Om - \ol{B(0,R_0)}$, the weight $w$ is bounded below by a positive constant, so the classical multiplicative trace inequality on $U$ yields
	\begin{equation*}
		\|\ga v\|_{L^2(\pt\Om)}^2 \leq C\|v\|_{L^2(U)}\|v\|_{H^1(U)} \leq C\|v\|_{L^2(\Om)}\|v\|_{H_b^1(\Om;w)},  \text{ for all } v\in H_b^1(\Om;w).
	\end{equation*}
Moreover, the uniform estimates give
\[
\begin{aligned}
	\{\vp^m\}_{m\in\N}
	&\text{ bounded in }L^\infty(0,T;H_b^1(\Om;w)),\\
	\{\pt_t\vp^m\}_{m\in\N}
	&\text{ bounded in }L^\infty(0,T;L^2(\Om)).
\end{aligned}
\]
Since $H_b^1(\Om;w)\hookrightarrow L^2(\Om)$ is compact by Lemma \ref{06.23.L2}, the Aubin--Lions lemma implies that, up to a further subsequence,
	\begin{equation*}
		\vp^m\ra \wh\vp  \text{ strongly in } C([0,T]; L^2(\Om)).
	\end{equation*}
	Applying the multiplicative trace inequality above to $\vp^m - \wh\vp$ together with \eqref{06.24.9} and \eqref{06.24.15}, we deduce that
	\begin{equation*}
		\max_{t\in[0,T]}\|\ga\vp^m(t) - \ga\wh\vp(t)\|_{L^2(\pt\Om)}^2 \leq C \max_{t\in[0,T]}\|\vp^m(t) - \wh\vp(t)\|_{L^2(\Om)} \ra 0  \text{ as } m\ra\iy,
	\end{equation*}
	that is, $\ga\vp^m \ra \ga\wh\vp$ strongly in $C([0,T]; L^2(\pt\Om))$. By the uniqueness of distributional limits and \eqref{06.24.14}, it follows that $\ga\wh\vp \in H^1(0,T; L^2(\pt\Om))$ and $g = \sqrt{\be}\,\pt_t(\ga\wh\vp)$.

{\it Step 6}. Verification of condition (i) in Definition~\ref{06.24.D1}.
	
	Let $k\in\N$, and consider a test function of the form
	\begin{equation}\label{06.25.1}
		\psi(x,t)=\sum_{n=1}^k \psi_n(t)\Phi_n(x),  \text{ with } \psi_n\in C^2[0,T] \text{ for all } n=1,\ldots, k.  
	\end{equation}
	Multiplying \eqref{06.24.7} by $\psi_n(t)$ and summing over $n=1,\ldots, k$, for all $m\geq k$ we get
	\begin{equation}\label{06.25.6} 
		\begin{split}
			&\int_0^T\lg \pt_{tt}\vp^m(t), \psi(t)\rg_{H_b^{-1}(\Om;w),H_b^1(\Om;w)}\df t+\int_0^T a(\vp^m(t), \psi(t))\df t\\
			&\hspace{4.5mm}+\iint_{\Sigma}\be\,\pt_t(\ga\vp^m)(\ga\psi)\df S\df t\\
			&=\iint_Q f^m\psi\df x\df t. 
		\end{split}
	\end{equation}
	Passing to the limit as $m\ra\iy$ in \eqref{06.25.6} and using \eqref{06.24.14}, we obtain
	\begin{equation}\label{06.25.2}
		\begin{split} 
			&\int_0^T\lg \pt_{tt}\wh\vp(t), \psi(t)\rg_{H_b^{-1}(\Om;w),H_b^1(\Om;w)}\df t+\int_0^T a(\wh\vp(t), \psi(t))\df t+\iint_{\Sigma}\sqrt{\be}\,g(\ga\psi)\df S\df t\\
			&=\iint_Q f\psi\df x\df t. 
		\end{split} 
	\end{equation}
	Since the set of functions $\psi$ of the form \eqref{06.25.1} is dense in $L^2(0,T;H_b^1(\Om;w))$, it follows by continuity that \eqref{06.25.2} holds for all $\psi\in L^2(0,T; H_b^1(\Om;w))$. 
	
Now substituting $g=\sqrt{\be}\,\pt_t(\ga\wh\vp)$ (established in Step 5) into \eqref{06.25.2} and taking $\psi(x,t) = \eta(t)v(x)$ with $\eta\in C_0^\iy(0,T)$ and $v\in H_b^1(\Om;w)$, we deduce by the Lebesgue differentiation theorem and the separability of $H_b^1(\Om;w)$ that
	\begin{equation}\label{06.25.8}
		\lg\pt_{tt}\wh\vp(t), v\rg_{H_b^{-1}(\Om;w),H_b^1(\Om;w)}+a(\wh\vp(t), v)+\int_{\pt\Om} \be\,[\pt_t(\ga\wh\vp)](t)(\ga v)\df S=(f(t),v)_{L^2(\Om)},
	\end{equation}
for a.e.~$t\in [0,T]$ and all $v\in H_b^1(\Om;w)$. This verifies condition (i) in Definition~\ref{06.24.D1}.

{\it Step 7}. Verification of condition (ii) in Definition~\ref{06.24.D1}.
	
Let $\zeta\in C^\iy([0,T])$ satisfy
$\zeta(T)=\zeta'(T)=0$. For $v\in H_b^1(\Om;w)$, set
$\psi(t)=\zeta(t)v$ and $\psi_m(t)=\zeta(t)P_mv$.
Testing the Galerkin equations with $\psi_m$ and
integrating twice by parts in time gives
\begin{equation*}
	\begin{split}
		&\iint_Q\vp^m\pt_{tt}\psi\df x\df t
		+\int_0^T a(\vp^m(t),\psi(t))\df t\\
		&\quad+\iint_\Sigma\be\,\pt_t(\ga\vp^m)
		(\ga\psi_m)\df S\df t\\
		&=\iint_Q f^m\psi\df x\df t
		+\zeta(0)(\pt_t\vp^m(0),v)_{L^2(\Om)}
		-\zeta'(0)(\vp^m(0),v)_{L^2(\Om)}.
	\end{split}
\end{equation*}
The projection can be removed from the bulk terms because $\vp^m,\pt_{tt}\vp^m,f^m\in V_m$ and $a(\vp^m,(I-P_m)v)=0$. It cannot be removed from the boundary damping term at finite $m$. Since $P_mv\to v$ in $H_b^1(\Om;w)$, the trace estimate and the uniform boundary dissipation bound imply
\[
\left|\iint_\Sigma\be\,\pt_t(\ga\vp^m)
\ga(\psi_m-\psi)\df S\df t\right|
\leq C\|\zeta\|_{L^2(0,T)}
\|P_mv-v\|_{H_b^1(\Om;w)}\longrightarrow0.
\]
We can therefore pass to the limit in this identity using \eqref{06.24.5}, \eqref{06.24.6}, \eqref{06.24.14}, and Step 5. We obtain
\begin{equation}\label{06.25.7}
		\begin{split}
			&\iint_Q\wh \vp \pt_{tt}\psi\df x\df t + \int_0^T a(\wh\vp(t),\psi(t))\df t + \iint_\Sigma \be\,\pt_t(\ga\wh\vp)(\ga\psi)\df S\df t\\
			&=\iint_Q f \psi\df x\df t+\zeta(0)(\vp^1, v)_{L^2(\Om)}-\zeta'(0)(\vp^0, v)_{L^2(\Om)}. 
		\end{split}
	\end{equation}
	On the other hand, integrating by parts with respect to $t\in [0,T]$ in \eqref{06.25.2} (with $g = \sqrt{\be}\,\pt_t(\ga\wh\vp)$) and using \eqref{06.24.16}, we obtain 
	\begin{equation*}
		\begin{split}
			&\iint_Q \wh\vp \pt_{tt}\psi\df x\df t + \int_0^T a(\wh\vp(t),\psi(t))\df t + \iint_\Sigma \be\,\pt_t(\ga\wh\vp)(\ga\psi)\df S\df t\\
			&=\iint_Q f\psi\df x\df t+\zeta(0)\lg \pt_t\wh \vp(0), v\rg_{H_b^{-1}(\Om;w),H_b^1(\Om;w)}-\zeta'(0)(\wh\vp(0),v)_{L^2(\Om)}. 
		\end{split}
	\end{equation*}
	Comparing this identity with \eqref{06.25.7} and choosing $\zeta$ arbitrarily with $\zeta(0)=1, \zeta'(0)=0$ and then $\zeta(0)=0, \zeta'(0)=1$, we deduce that for all $v\in H_b^1(\Om;w)$,
	\begin{equation*}
		(\wh\vp(0),v)_{L^2(\Om)} = (\vp^0,v)_{L^2(\Om)} \quad \text{and} \quad \lg \pt_t\wh\vp(0), v\rg_{H_b^{-1}(\Om;w),H_b^1(\Om;w)} = (\vp^1,v)_{L^2(\Om)}.
	\end{equation*}
	Since $H_b^1(\Om;w)$ is dense in $L^2(\Om)$, it follows that
	\begin{equation*}
		\wh\vp(0)=\vp^0 \quad \text{in } L^2(\Om) \qquad \text{and} \qquad \pt_t\wh\vp(0)=\vp^1 \quad \text{in } H_b^{-1}(\Om;w). 
	\end{equation*}
This verifies condition (ii) in Definition~\ref{06.24.D1}.

{\it Step 8}.  Uniqueness of the weak solution.
	
By linearity, it suffices to show that any weak solution $\vp$ to \eqref{06.23.5} with respect to $(\vp^0,\vp^1,f) = (0,0,0)$ vanishes identically. 
	
We first justify $(\ga\vp)(0)=0$ without using continuity in the energy space. Set $V=H_b^1(\Om;w)$ and $H=L^2(\Om)$. The multiplicative trace inequality gives
	\[
	\|\ga v\|_{L^2(\pt\Om)}^2
	\leq C\|v\|_H\|v\|_V,\qquad v\in V.
	\]
Since $\vp\in H^1(0,T;H)$ and $\vp(0)=0$ in $H$, for every $0<h<T$ we have
	\[
	\int_0^h\|\vp(t)\|_H^2\df t
	\leq\frac{h^2}{2}\int_0^h\|\pt_t\vp(t)\|_H^2\df t.
	\]
	Consequently,
	\begin{equation*}
		\begin{split}
			\frac1h\int_0^h\|\ga\vp(t)\|_{L^2(\pt\Om)}^2\df t
			&\leq\frac C h
			\left(\int_0^h\|\vp(t)\|_H^2\df t\right)^{1/2}
			\left(\int_0^h\|\vp(t)\|_V^2\df t\right)^{1/2}\\
			&\leq C
			\left(\int_0^h\|\pt_t\vp(t)\|_H^2\df t\right)^{1/2}
			\left(\int_0^h\|\vp(t)\|_V^2\df t\right)^{1/2}
			\longrightarrow0.
		\end{split}
	\end{equation*}
Because $\ga\vp\in H^1(0,T;L^2(\pt\Om))$, its trace is continuous in time. The last limit therefore proves $(\ga\vp)(0)=0$ in $L^2(\pt\Om)$.

	For each fixed $s\in [0,T]$, define
	\begin{equation*}
		\psi(t)=
		\begin{cases}
			\int_t^s \vp(\tau)\df \tau, &t\in [0,s], \\
			0, &t\in (s,T]. 
		\end{cases}
	\end{equation*}
	Clearly, $\psi\in H^1(0,T; H_b^1(\Om;w))$ with $\psi(s)=0$ and $\pt_t\psi(t)=-\vp(t)$ for $t\in [0,s]$. Testing Definition \ref{06.24.D1} (i) against $\psi(t)$ and integrating over $(0,T)$ yields
	\begin{equation*}
		\int_0^T\lg\pt_{tt}\vp(t), \psi(t)\rg_{H_b^{-1}(\Om;w),H_b^1(\Om;w)}\df t+\int_0^T a(\vp(t), \psi(t))\df t+\iint_{\Sigma}\be\,\pt_t(\ga\vp)(\ga\psi)\df S\df t=0. 
	\end{equation*}
Integrating by parts in time and using $\psi(s)=0$, $\vp(0)=0$ in $L^2(\Om)$, $(\ga\vp)(0)=0$ in $L^2(\pt\Om)$ as established above, and $\pt_t\vp(0)=0$ in $H_b^{-1}(\Om;w)$, we obtain
	\begin{equation*}
		\int_0^s (\pt_t\vp(t), \vp(t))_{L^2(\Om)}\df t-\int_0^s a(\pt_t\psi(t), \psi(t))\df t+\int_0^s\int_{\pt\Om} \be (\ga\vp)^2\df S\df t=0,
	\end{equation*}
	that is,
	\begin{equation*}
		\f{1}{2}\int_0^s\f{\df}{\df t}\|\vp(t)\|_{L^2(\Om)}^2\df t-\f{1}{2}\int_0^s\f{\df}{\df t} a(\psi(t),\psi(t))\df t+\int_0^s\int_{\pt\Om} \be (\ga\vp)^2\df S\df t=0. 
	\end{equation*}
	Evaluating the time integrals gives
	\begin{equation*}
		\f{1}{2}\|\vp(s)\|_{L^2(\Om)}^2+\f{1}{2}a(\psi(0),\psi(0))+\int_0^s\int_{\pt\Om} \be (\ga\vp)^2\df S\df t=0. 
	\end{equation*}
	Since all three terms on the left-hand side are nonnegative, we conclude that $\vp(s)=0$ in $L^2(\Om)$ for all $s\in [0,T]$, i.e., $\vp=0$ in $Q$.
	
	{\it Step 9}. Higher regularity and proof of \eqref{12.06.5}.
	 
	Define the space of compatible initial data
	\begin{equation*}
		\mathcal{D}_0 := \left\{(\vp^0, \vp^1) \in H_b^1(\Om;w) \times H_b^1(\Om;w) \colon \mcA\vp^0 + B\vp^1 \in L^2(\Om)\right\},
	\end{equation*}
	and note that $D(\mcA) \times H_0^1(\Om;w) \s \mathcal{D}_0$ is dense in $H_b^1(\Om;w) \times L^2(\Om)$. 
	
	Assume first that $(\vp^0, \vp^1) \in \mathcal{D}_0$ and $f \in H^1(0,T; L^2(\Om))$. Then we can apply Steps 1-8 to the differentiated problem with initial data $\wt\vp^0 := \vp^1 \in H_b^1(\Om;w)$, $\wt\vp^1 := f(0) - (\mcA\vp^0 + B\vp^1) \in L^2(\Om)$, and source term $\pt_t f \in L^2(Q)$ to obtain a unique weak solution
	\begin{equation*}
		\wt\vp \in L^\iy(0,T; H_b^1(\Om;w))  \text{ with }  \pt_t\wt\vp \in L^\iy(0,T; L^2(\Om)).
	\end{equation*}
	Setting $\vp(t) := \vp^0 + \int_0^t \wt\vp(\tau)\df \tau$ for $t \in [0,T]$, a direct verification shows that $\vp$ coincides with the unique weak solution to \eqref{06.23.5} with respect to $(\vp^0, \vp^1, f)$, and satisfies $\pt_t\vp = \wt\vp$. Consequently,
	\begin{equation*}
		\vp \in W^{1,\iy}(0,T; H_b^1(\Om;w)) \cap W^{2,\iy}(0,T; L^2(\Om)) \s C([0,T]; H_b^1(\Om;w)) \cap C^1([0,T]; L^2(\Om)), 
	\end{equation*}
	together with the higher-order energy estimate
	\begin{equation*}
		\begin{split}
			&\esssup_{t\in [0,T]}\left(\|\pt_{tt}\vp(t)\|_{L^2(\Om)}^2+\|\pt_t\vp(t)\|_{H_b^1(\Om;w)}^2\right)\\
			&\leq C\left(\|\vp^1\|_{H_b^1(\Om;w)}^2+\|\mcA\vp^0 + B\vp^1\|_{L^2(\Om)}^2+\|f\|_{H^1(0,T; L^2(\Om))}^2\right), 
		\end{split}
	\end{equation*}
	where the positive constant $C$ depends only on $N, \al, b, \Om$, and $T$. Taking $v = \pt_t\vp(t)\in H_b^1(\Om;w)$ in Definition \ref{06.24.D1} (i), the chain rule in $H_b^1(\Om;w)$ and $L^2(\Om)$ yields
	\begin{equation*}
		E'(t)+\int_{\pt\Om}\be |\pt_t(\ga \vp)(t)|^2\df S=(f(t),\pt_t\vp(t))_{L^2(\Om)}  \text{ for a.e.~} t\in [0,T]. 
	\end{equation*}
	Integrating over $[s,t]$ for any $0 \leq s \leq t \leq T$, we obtain \eqref{12.06.5}. 
	
	Finally, for general $(\vp^0,\vp^1,f)\in H_b^1(\Om;w)\ts L^2(\Om)\ts L^2(Q)$, by a standard density argument together with the energy estimate \eqref{06.24.2} applied to differences of approximating solutions, we conclude that $\vp \in C([0,T]; H_b^1(\Om;w)) \cap C^1([0,T]; L^2(\Om))$ and that the energy identity \eqref{12.06.5} remains valid. This completes the proof.  
\end{proof}

\begin{remark}\label{12.06.R1}
The proof uses a continuous coercive symmetric form on $H_b^1(\Om;w)$, the compact embedding $H_b^1(\Om;w)\hra L^2(\Om)$, and a bounded trace operator. It therefore applies to every fixed regularized weight $w_\e$ as well, with $H_b^1(\Om;w_\e)$ equipped with its corresponding energy norm. In particular, the exact energy identity and continuity in the energy space are available before any stabilization estimate is proved.
\end{remark}

\begin{proof}[Proof of Proposition \ref{06.25.P1}]
	We first prove the necessity. Let $\psi\in C^\iy(\ol Q)$ satisfy $\psi(T)=\pt_t\psi(T)=0$. Integrating by parts with respect to $t\in [0,T]$ and using Definition \ref{06.24.D1} (ii), we have
	\begin{equation*}
		\int_0^T\lg \pt_{tt}\vp(t), \psi(t)\rg_{H_b^{-1}(\Om;w),H_b^1(\Om;w)}\df t
		=\iint_Q \vp \pt_{tt}\psi\df x\df t-\int_\Om \vp^1\psi(0)\df x+\int_\Om \vp^0 \pt_t\psi(0)\df x.
	\end{equation*}
	Integrating Definition \ref{06.24.D1} (i) with $v=\psi(t)\in H_b^1(\Om;w)$ over $(0,T)$ and substituting the identity above yields \eqref{06.23.6}.
	
	We next prove the sufficiency in three steps. 
	
	{\it Step 1}. Proof that $\pt_{tt}\vp\in L^2(0,T;H_b^{-1}(\Om;w))$.
	
	Set $V=H_b^1(\Om;w)$, $H=L^2(\Om)$, and $Y=L^2(\pt\Om)$. Define $\ga^*:Y\to V'$ by
	\[
	\langle\ga^*q,v\rangle_{V',V}
	=\int_{\pt\Om}q\,\ga v\df S.
	\]
	Let $h=\pt_t(\ga\vp)$. The assumptions and $\be\geq c_0>0$ imply $h\in L^2(0,T;Y)$. Define
	\[
	F(t)=f(t)-\mcA\vp(t)-\ga^*(\be h(t)).
	\]
	By the boundedness of the form operator and the trace,
	\[
	\|F(t)\|_{V'}\leq C\bigl(\|f(t)\|_H
	+\|\vp(t)\|_V+\|h(t)\|_Y\bigr),
	\]
	so $F\in L^2(0,T;V')$. Taking $\psi(x,t)=\eta(t)v(x)$ in \eqref{06.23.6}, where $\eta\in C_0^\iy(0,T)$ and $v\in C^\iy(\ol\Om)$, yields
	\[
	\int_0^T(\vp(t),v)_H\eta''(t)\df t
	=\int_0^T\langle F(t),v\rangle_{V',V}\eta(t)\df t.
	\]
	By density this identity holds for every $v\in V$. It identifies the second time derivative as a $V'$-valued distribution, and proves
	\begin{equation}\label{06.25.11}
		\pt_{tt}\vp=f-\mcA\vp
		-\ga^*\bigl(\be\,\pt_t(\ga\vp)\bigr)
		\in L^2(0,T;H_b^{-1}(\Om;w)).
	\end{equation}
	
{\it Step 2}. Verification of condition (i) in Definition~\ref{06.24.D1}.
	
	Let $t\in (0,T)$, and set $\de_0=\f{1}{4}\min\{t,T-t\}$. For each $\de\in (0,\de_0)$ and $\e\in (0,\de)$, choose $\zeta\in C^\iy(\R)$ with $0\leq \zeta \leq 1$ such that 
	\begin{equation*}
		\zeta=1 \text{ on } (t-\de,t+\de), \quad \zeta=0  \text{ on } (-\iy, t-\de-\e)\cup (t+\de+\e,\iy).
	\end{equation*}
	For any $v\in C^\iy(\ol\Om)$, taking $\psi(x,s)=\zeta(s) v(x)$ in \eqref{06.23.6} and integrating by parts with respect to $s\in [0,T]$, we get
	\begin{equation*}
		\begin{split} 
		&\int_0^T\zeta(s) \lg \pt_{tt}\vp(s), v\rg_{H_b^{-1}(\Om;w),H_b^1(\Om;w)} \df s+\int_0^T\zeta(s) a(\vp(s), v)\df s+\iint_{\Sigma} \be\,\pt_s(\ga\vp)\zeta(\ga v)\df S\df s\\
		&=\int_0^T\zeta(s)(f(s), v)_{L^2(\Om)}\df s. 
		\end{split} 
	\end{equation*}
	Letting $\e\ra 0^+$, we obtain 
	\begin{equation*}
		\begin{split} 
		&\int_{t-\de}^{t+\de}\lg \pt_{tt}\vp(s), v\rg_{H_b^{-1}(\Om;w),H_b^1(\Om;w)}\df s+\int_{t-\de}^{t+\de} a(\vp(s), v)\df s+\int_{t-\de}^{t+\de}\int_{\pt \Om} \be\,\pt_s(\ga\vp)(\ga v)\df S\df s\\
		&=\int_{t-\de}^{t+\de}(f(s),v)_{L^2(\Om)}\df s. 
		\end{split} 
	\end{equation*}
	Dividing by $2\de$ and letting $\de\ra 0^+$, by the Lebesgue differentiation theorem and the separability of $H_b^1(\Om;w)$ (together with the density of $C^\iy(\ol\Om)$ in $H_b^1(\Om;w)$), we conclude that
	\begin{equation*}
		\lg \pt_{tt}\vp(t), v\rg_{H_b^{-1}(\Om;w),H_b^1(\Om;w)}+a(\vp(t), v)+\int_{\pt\Om} \be\,\pt_t(\ga\vp)(t)(\ga v)\df S=(f(t),v)_{L^2(\Om)},
	\end{equation*}
for a.e.~$t\in [0,T]$ and all $v\in H_b^1(\Om;w)$. This verifies condition (i) in Definition~\ref{06.24.D1}.
	
{\it Step 3}. Verification of condition (ii) in Definition~\ref{06.24.D1}.
	
Since $\vp\in H^1(0,T; L^2(\Om))$ and $\pt_t\vp\in H^1(0,T; H_b^{-1}(\Om;w))$, we have
	\begin{equation*}
		\vp\in C([0,T]; L^2(\Om))  \text{ and }  \pt_t\vp\in C([0,T]; H_b^{-1}(\Om;w)).
	\end{equation*}
	For any $\psi(x,t)=\zeta(t)v(x)$ with $\zeta\in C^\iy([0,T])$ satisfying $\zeta(T)=\zeta'(T)=0$ and $v\in C^\iy(\ol\Om)$, integrating by parts with respect to $t\in [0,T]$ gives
\begin{equation*}
	\begin{split}
		\iint_Q\vp\pt_{tt}\psi\df x\df t
		&=\int_0^T
		\langle\pt_{tt}\vp(t),\psi(t)\rangle_
		{H_b^{-1}(\Om;w),H_b^1(\Om;w)}\df t\\
		&\quad+\langle\pt_t\vp(0),\psi(0)\rangle_
		{H_b^{-1}(\Om;w),H_b^1(\Om;w)}
		-(\vp(0),\pt_t\psi(0))_{L^2(\Om)}.
	\end{split}
\end{equation*}
Substituting this identity into \eqref{06.23.6} and using condition (i) in Definition~\ref{06.24.D1}, as established in Step 2, we obtain
	\begin{equation*}
		\zeta(0)\lg \pt_t\vp(0), v\rg_{H_b^{-1}(\Om;w),H_b^1(\Om;w)}-\zeta'(0)(\vp(0), v)_{L^2(\Om)} = \zeta(0)(\vp^1, v)_{L^2(\Om)}-\zeta'(0)(\vp^0, v)_{L^2(\Om)}. 
	\end{equation*}
	By the arbitrariness of $\zeta$ and the density of $C^\iy(\ol\Om)$ in both $H_b^1(\Om;w)$ and $L^2(\Om)$, it follows that
	\begin{equation*}
		\vp(0)=\vp^0   \text{ in } L^2(\Om),  \text{ and }   \pt_t\vp(0)=\vp^1  \text{ in } H_b^{-1}(\Om;w). 
	\end{equation*}
	This completes the proof of Proposition \ref{06.25.P1}. 
\end{proof}

\begin{proof}[Proof of Theorem \ref{06.25.T1}]
The Galerkin construction and the subsequent arguments in the proof of Theorem~\ref{06.24.T1} apply with $w_\e$ in place of $w$. The uniform Poincar\'e inequality in Lemma~\ref{06.25.L1} replaces Lemma~\ref{06.23.L3}. Since $w_\e=w$ near $\pt\Om$, the boundary trace estimates used in that proof also have constants independent of $\e$. Consequently, the energy estimates have the stated uniform constants.
\end{proof}

\begin{proof}[Proof of Proposition \ref{06.26.P1}]
	The proof of this proposition is identical to that of Proposition \ref{06.25.P1}.
\end{proof}

\section*{Declarations}
\textbf{Conflict of interest} The authors have not disclosed any conflict of interest.


\begin{thebibliography}{}  
	\bibitem{Alabau}
	F. Alabau-Boussouira, P. Cannarsa and G. Leugering, Control and Stabilization of Degenerate Wave Equations, {\it SIAM J. Control Optim.}, 55(2017), 2050-2085.
	
	\bibitem{Arendt}
	W. Arendt and C. J. K. Batty, Tauberian theorems and stability of one-parameter semigroups, {\it Trans. Amer. Math. Soc.}, 306(1988), 837-852.
	
	
	
	\bibitem{Bardos}
	C. Bardos, G. Lebeau and J. Rauch, Sharp sufficient conditions for the observation, control, and stabilization of waves from the boundary, {\it SIAM J. Control Optim.}, 30(1992), 1024-1065. 
	
	\bibitem{Batty}
	C. J. K. Batty and T. Duyckaerts, Non-uniform stability for bounded semi-groups on Banach spaces, {\it J. Evol. Equ.}, 8(2008), 765-780.
	
	\bibitem{Borichev}
	A. Borichev and Y. Tomilov, Optimal polynomial decay of functions and operator semigroups, {\it Math. Ann.}, 347(2010), 455-478.
	
	
	
	\bibitem{Brezis}
	H. Brezis, {\it Functional Analysis, Sobolev Spaces and Partial Differential Equations}, Springer, New York, 2011. 
	
	\bibitem{Chen}
	G. Chen, Energy estimates and exact boundary value controllability for the wave equation in a bounded domain, {\it J. Math. Pures Appl.}, 58(1979), 249-274. 
	
	\bibitem{Chen1}
	G. Chen, Control and stabilization for the wave equation in a bounded domain, {\it SIAM J. Control Optim.}, 17(1979), 66-81.
	
	
	\bibitem{Coron}
	J.-M. Coron, {\it Control and Nonlinearity}, American Mathematical Society, Providence, RI, 2007.
	
	\bibitem{Evans}
	L. C. Evans, {\it Partial Differential Equations}, 2nd ed., American Mathematical Society, Providence, RI, 2010.
	
	
	\bibitem{Fragnelli}
	G. Fragnelli  and  D. Mugnai, Degenerate Drifted Wave Equations in Nondivergence Form: Nonlinear Stabilization, {\it J. Optim. Theory Appl.}, 2025.
	
	\bibitem{Fursikov}
	A.V. Fursikov, O.Yu. Imanuvilov, {\it Controllability of Evolution Equations}, Lecture Note Series, vol. 34, Research Institute of Mathematics, Seoul National University, Seoul, 1996.
	
	
	\bibitem{GC}
	J. Garc\'ia-Cuerva and J.L. Rubio de Francia, {\it Weighted Norm Inequalities and Related Topics}, North-Holland Publishing Co., Amsterdam, 1985.
	
	\bibitem{Gearhart}
	L. M. Gearhart, Spectral theory for contraction semigroups on Hilbert space, {\it Trans. Amer. Math. Soc.}, 236(1978), 385-394.
	
	
	\bibitem{Guo}
	B.-Z. Guo, D.-H. Yang and J. Zhong, A Shape Design Approximation for Degenerate
	Partial Differential Equations with Degenerate Part Boundary and Application, {\it J. Optim. Theory Appl.}, 209(2026),  https://doi.org/10.1007/s10957-026-03011-4.
	
	
	\bibitem{Heinonen}
	J. Heinonen and T. Kilpel\"ainen and O. Martio, {\it Nonlinear Potential Theory of Degenerate Elliptic Equations}, Oxford University Press, New York, 1993.
	
	\bibitem{Komornik}
	V. Komornik, {\it Exact Controllability and Stabilization. The Multiplier Method}, Wiley-Masson, Paris, 1994.
	
	\bibitem{Lasiecka}
	I. Lasiecka and R. Triggiani, Riccati equations for hyperbolic partial differential equations with $L_2(0,T; L_2(\Ga))$---Dirichlet boundary Terms, {\it SIAM J. Control Optim.}, 24(1986), 884-925.
	
	\bibitem{Lasiecka1}
	I. Lasiecka, J.L. Lions and R. Triggiani, Non homogeneous boundary value problems for second order hyperbolic operators, {\it J. Math. Pures Appl. (9)}, 65(1986), 149-192.
	
	\bibitem{Laurent}
	C. Laurent and M. L\'eautaud, Logarithmic decay for damped hypoelliptic wave and Schr\"odinger equations, {\it J. Math. Pures Appl.}, 144(2020), 1-68.
	
	\bibitem{Lebeau}
	G. Lebeau, \'Equation des ondes amorties, in {\it Algebraic and Geometric Methods in Mathematical Physics}, Kluwer Acad. Publ., Dordrecht, 1996, 73-109.
	
	\bibitem{LebeauRobbiano}
	G. Lebeau and L. Robbiano, Stabilisation de l'\'equation des ondes par le bord, {\it Duke Math. J.}, 86(1997), 465-491.
	
	
	\bibitem{Lions}
	J.L. Lions, Exact controllability, stabilizability and perturbations for distributed systems, {\it SIAM Rev.}, 30(1988), 1-68.
	
	\bibitem{Lyubich}
	Yu. I. Lyubich and Q. P. V\~u, Asymptotic stability of linear differential equations in Banach spaces, {\it Studia Math.}, 88(1988), 37-42.
	
	
	\bibitem{Pazy}
	A. Pazy, {\it Semigroups of Linear Operators and Applications to Partial Differential Equations}, Springer, New York, 1983.
	
	\bibitem{Privat}
	Y. Privat, E. Tr\'elat, and E. Zuazua, Optimal observability of the multi-dimensional wave and Schr\"odinger equations in quantum ergodic domains, {\it J. Eur. Math. Soc.}, 18(2016), 1043-1111.
	
	\bibitem{Pruss}
	J. Pr\"uss, On the spectrum of $C_0$-semigroups, {\it Trans. Amer. Math. Soc.}, 284(1984), 847-857.
	
	\bibitem{Simon}
	J. Simon, Compact sets in the space $L^p(0,T; B)$, {\it Ann. Mat. Pura Appl.}, 146(1987),  65-96.
	
	
	
	\bibitem{Rousseau}
	J. Le Rousseau, G. Lebeau, and L. Robbiano, {\it
	Elliptic Carleman Estimates and Applications to Stabilization and Controllability. Vol. I. Dirichlet Boundary Conditions on Euclidean Space}
	Birkh\"auser, Cham, 2022.
	
	\bibitem{Russell}
	D.L. Russell, Decay rates for weakly damped systems in Hilbert space obtained
	with control-theoretic methods, {\it J. Differential Equations},  19(1975), 344-370.
	
	\bibitem{Triggiani}
	R. Triggiani, Wave equation on a bounded domain with boundary dissipation: an operator approach, {\it J. Math. Anal. Appl.}, 137(1989), 438-461.
	
	
	\bibitem{Weiss}
	M. Tucsnak and G. Weiss, {\it Observation and Control for Operator Semigroups}, Birkh\"auser, Basel, 2009.
	
	\bibitem{Wu}
	W. Wu, Y. Hu, Y. Liu and D. Yang, 
	Carleman estimates for degenerate parabolic equations with single interior degeneracy point and applications,  {\it Math. Control Relat. Fields}, 17(2026), 1-44.
	
	\bibitem{Wu1}
	W. Wu, Y. Hu, D. Yang and J. Zhong, Approximation of elliptic equations with interior single-point degeneracy and its application to weak unique continuation property, {\it ESAIM: COCV}, 32(2026), 30. 
	
	
	\bibitem{Yang9}
	D.-H. Yang, M. Gu, B.-Z. Guo, G. Shokor, Null controllability for degenerate parabolic equations with internal control applied on a measurable subset, {\it J. Math. Anal. Appl.}, 566(2027), 131072.
	
	\bibitem{YangGuShokorZhouSDH}
	D.-H. Yang, M. Gu, G. Shokor and Y. Zhou, Optimal logarithmic stabilization for a weakly degenerate wave equation with boundary feedback, https://doi.org/10.48550/arXiv.2612.10614.
	
	\bibitem{Yang}
	D.-H. Yang, B.-Z. Guo, Null controllability of a class of degenerate parabolic equations subject to Dirichlet boundary conditions, {\it Syst. Control Lett.}, 209(2026), 106361.
	
	\bibitem{Yang8}
	D.H. Yang and B.-Z. Guo, Shape design for a class of high-dimensional parabolic equations with boundary degeneracy and applications to boundary observability, {\it Syst. Control Lett.},  219(2027), 106635.
	
	
	\bibitem{Yang3}
	D.H. Yang, W. Wu, B.Z. Guo, and S. Chai, On exact controllability for a class of 2-D Grushin hyperbolic equation,
	{\it J. Differential Equations}, 448(2025),   113710.
	
	\bibitem{Yang5}
	D. Yang and J. Zhong, Observability inequality of backward stochastic heat equations
	for measurable sets and its applications, {\it SIAM J. Control Optim.}, 54(2016), 1157-1175.
	
	\bibitem{Yang2}
	D.H. Yang and J. Zhong, Non-homogeneous boundary value problems for second-order degenerate hyperbolic equations and their applications, https://arxiv.org/abs/2602.07271.
	
	\bibitem{Yao}
	P.-F. Yao, On the observability inequalities for exact controllability of wave equations
	with variable coefficients, {\it SIAM J. Control Optim.}, 37(1999), 1568-1599.
	
	\bibitem{Zuazua}
	E. Zuazua, {\it Exact Controllability and Stabilization of the Wave Equation}, Springer, Cham, 2024.

\end{thebibliography}
\end{document}